\documentclass[reqno]{amsart}
\usepackage{amsthm,amsmath,amssymb}
\usepackage{stmaryrd,mathrsfs}
\usepackage{hyperref}
\usepackage{esint,soul}
\usepackage{tikz}
\usepackage{amsmath}

\usetikzlibrary{patterns,arrows,decorations.pathreplacing}

\allowdisplaybreaks

\DeclareMathOperator*{\essinf}{ess\,inf}

\newcommand{\dist}[0]{\operatorname{dist}}

\newcommand{\Tphid}{T^{d,\varphi}}

\newcommand{\loc}[0]{\operatorname{loc}}

\newcommand{\R}{\mathbb{R}}

\newcommand{\Z}{\mathbb{Z}}

\newcommand{\eps}[0]{\varepsilon}

\swapnumbers \numberwithin{equation}{section}

\theoremstyle{plain}
\newtheorem{theorem}[equation]{Theorem}
\newtheorem{proposition}[equation]{Proposition}

\newtheorem{lemma}[equation]{Lemma}

\newtheorem*{theorem*}{Theorem}

\theoremstyle{definition}
\newtheorem{definition}[equation]{Definition}

\theoremstyle{remark}
\newtheorem{remark}[equation]{Remark}
\newtheorem{example}[equation]{Example}
\newtheorem{basicfact}[equation]{Basic Fact}

\makeatletter
\@namedef{subjclassname@2010}{%
  \textup{2010} Mathematics Subject Classification}
\makeatother

\begin{document}

\title[A $BLO$-type John-Nirenberg space and maximal functions]{A $BLO$-type lower John-Nirenberg space and maximal functions}

\author[G. Dafni]{Galia Dafni}
\address{(G.D.) Concordia University, Department of Mathematics and Statistics, Montr\'eal, Qu\'ebec, H3G 1M8, Canada}
\email{galia.dafni@concordia.ca}

\author[R. Gibara]{Ryan Gibara}
\address{(R.G.) Cape Breton University, Department of Mathematics, Physics and Geology, Sydney, Nova Scotia, B1M 1A2, Canada}
\email{ryan\textunderscore gibara@cbu.ca}

\author[T. Takala]{Timo Takala}
\address{(T.T.) Aalto University, Department of Mathematics and Systems analysis, Espoo, Finland}
\email{timo.i.takala@aalto.fi}

\thanks{G.D. was partially supported by the Natural Sciences and Engineering Research Council (NSERC) of Canada and the Centre de recherches mathématiques (CRM). R.G. was partially supported by the Natural Sciences and Engineering Research Council (NSERC) of Canada grant RGPIN-2025-05905. T.T. was partially supported by the Finnish Cultural Foundation.}

\date{\today}


\begin{abstract}
In this paper, we introduce a subset $LJN_p$ of the John-Nirenberg space $JN_p$ that is defined in terms of lower oscillations. We prove that $LJN_p$ is non-trivial in the sense that it neither coincides with $L^p$ nor $JN_p$. Moreover, we show that the dyadic Hardy-Littlewood maximal function, which is known to be bounded on dyadic $JN_p$, actually maps dyadic $JN_p$ functions to dyadic $LJN_p$ functions. Lastly, we show that the non-dyadic Hardy-Littlewood maximal function does not map $JN_p$ to $JN_p$, nor $LJN_p$ to $JN_p$.
\end{abstract}

\maketitle

\section{Introduction}

In 1961, John and Nirenberg \cite{johnnirenberg} introduced functions of bounded mean oscillation. The space $BMO$ has found important applications in partial differential equations and harmonic analysis. For a cube $Q_0\subset\R^n$, a function $f\in L^1(Q_0)$ is in $BMO(Q_0)$ if 
\[
\|f\|_{BMO}:=\sup \fint_{Q}|f-f_Q|<\infty,
\]
where the supremum is taken over subcubes $Q\subseteq Q_0$ and $f_Q$ denotes the integral average of $f$ on $Q$. Throughout this paper, cubes will always be assumed to have sides parallel to the coordinate axes. When the cubes are restricted to being dyadic, we obtain the dyadic $BMO$ space, $BMO^d(Q_0)$.

In the same article, John and Nirenberg introduced a variant of the $BMO$ condition, which has been used to define what is now called the John-Nirenberg space with parameter $1<p<\infty$, denoted by $JN_p$.
A function $f\in L^1(Q_0)$ is in $JN_p(Q_0)$ if 
\[
\|f\|^p_{JN_p}:=\sup \sum_i |Q_i|\left(\fint_{Q_i}|f-f_{Q_i}|\right)^p<\infty,
\]
where the supremum is taken over all collections of pairwise disjoint cubes $\{Q_i\}$ in $Q_0$. When the cubes in the collections are restricted to being dyadic, we obtain the dyadic $JN_p$ space, $JN_p^d(Q_0)$.
Aside from the trivial inclusion $BMO(Q_0)\subseteq JN_p(Q_0)$, the $BMO$ norm of $f$ is the limit of the $JN_p$ norms of $f$ as $p\rightarrow\infty$.
For a selection of literature on the John-Nirenberg space, see {\cite{bev,brudnyibrudnyi,dominguezmilman,ritva,marolasaari,myyryläinen}}.

From an inequality shown in \cite{johnnirenberg} that has become known as the John-Nirenberg inequality for $JN_p$, it follows that $JN_p(Q_0)\subseteq L^{p,\infty}(Q_0)$. This inclusion is strict due an example found in \cite{aaltoberkovitskansanenyue}, and in \cite[Theorem 5.2]{takala} this inclusion (modulo constants) was proven for the space $JN_p(\mathbb{R}^n)$.
{For other generalizations of the John-Nirenberg inequality, see {\cite{aaltoberkovitskansanenyue,berkovitskinnunenmartell,kinnunenmyyryläinen,taoyangyuan1}}.}

On the other hand, we have the inclusion $L^p(Q_0)\subseteq JN_p(Q_0)$, and the two spaces coincide in the case of monotone functions on an interval. This was shown in \cite{dafnihytönenkorteyue}, where the strictness of the inclusion (or non-triviality of $JN_p$) was proved by means of a highly oscillatory example. In \cite{takala}, this inclusion (modulo constants) for all of $\R^n$ was proved and examples showing the nontriviality of the vanishing subspace $VJN_p$ were given.
{See \cite{kortetakala,taoyangyuan2} for more on the space $VJN_p$.}

Introduced in \cite{coifmanrochberg}, the set $BLO(Q_0)$ of functions with bounded lower oscillation is a distinguished subset of $BMO$ defined by the condition 
\[
\|f\|_{BLO}:=\sup \fint_{Q}[f-\essinf_Qf]<\infty,
\]
where the supremum is taken over subcubes $Q\subseteq Q_0$ and $\essinf_Qf$ denotes the essential infimum of $f$ on $Q$.
When the cubes are restricted to being dyadic, we obtain the dyadic $BLO$ space, $BLO^d(Q_0)$.
The (uncentered) Hardy-Littlewood maximal operator $M$ (see Definition \ref{maximaldef}) is known to be bounded on $BMO(Q_0)$ \cite{bennettdevoresharpley,chiarenzafrasca}.
It was shown in \cite{bennett} that the maximal operator is bounded from $BMO(Q_0)$ to $BLO(Q_0)$, and a characterization of $BLO(Q_0)$ was provided in terms of maximal functions.

In the present paper, we introduce an analogous subset of $JN_p$, the lower John-Nirenberg space $LJN_p$, defined by the condition that  
\[
\|f\|^p_{LJN_p}:=\sup \sum_i |Q_i|\left(\fint_{Q_i}[f-\essinf_{Q_i}f]\right)^p<\infty,
\]
where the supremum is taken over all collections of pairwise disjoint cubes $\{Q_i\}$ in $Q_0$. When the cubes in the collections are restricted to being dyadic, we obtain the dyadic $LJN_p$ space, $LJN_p^d(Q_0)$. As in the case of $BMO$, we have that $BLO(Q_0)\subseteq LJN_p(Q_0)$ and $\|f\|_{LJN_p(Q_0)}\rightarrow\|f\|_{BLO(Q_0)}$ as $p\rightarrow\infty$ (see Proposition \ref{propo-inclusions}).

The first main goal of this paper is to investigate the relationship between this new space $LJN_p$ and other related function spaces. In Proposition \ref{propo-inclusions}, we show that 
\[
\{f\in L^p(Q_0):f\geq 0\}\subseteq LJN_p(Q_0)\subseteq JN_p(Q_0)\] 
and
\[
LJN_p(Q_0)\subseteq LJN_p^d(Q_0)\subseteq JN_p^d(Q_0).\] 
Moreover, when $Q_0=(0,1)$, we have the following non-triviality results.

\begin{theorem*}
   Let $1<p<\infty$ and $Q_0$ be a cube in $\R^n$. The following hold.  
   \begin{enumerate}
       \item[(1)] There exist a nonnegative function in $JN_p(Q_0) \setminus LJN_p(Q_0)$ and a nonnegative function in $JN_p^d(Q_0) \setminus LJN_p^d(Q_0)$. Moreover, when $Q_0$ is an interval, the latter can be taken to be monotone decreasing.
       \item[(2)] There exists a nonnegative function in $LJN_p(Q_0) \setminus L^p(Q_0)$.
   \end{enumerate}
\end{theorem*}

The one-dimensional results can be found in Examples \ref{dyadic-example-JNp-not-LJNp}, \ref{exampleJNpnotLp} and \ref{LJNpexample}.
In Example \ref{original-dyadic-example}, it is also shown that $LJN_p(Q_0) \neq LJN_p^d(Q_0)$ in the one-dimensional case.
The general case can be obtained by rescaling and the trivial extension to higher dimensions as in \cite[Proposition 4.1]{dafnihytönenkorteyue}, the proof of which holds with the lower oscillation replacing the mean oscillation.

Motivated by the connection between $BLO$ and the maximal function, a main theme of this paper is to investigate the boundedness of the uncentered Hardy-Littlewood maximal function $M$ on $JN_p$ and its connection to the lower John-Nirenberg space.
Again, when the cubes are taken to be dyadic, we obtain the dyadic uncentered Hardy-Littlewood maximal function $M^d$. The boundedness and regularity properties of $M$ and $M^d$ (and their many variants) with respect to various function spaces is an active area of research, see \cite{BGMW, CMP, gibarakline, weigt1}.

In particular, the boundedness of $M^d$ on $JN_p^d(Q_0)$ was shown in \cite{kinnunenmyyryläinen}.
The second main result of the present paper strengthens this by showing that $M^d$ actually maps $JN_p^d(Q_0)$ into the smaller set $LJN_p^d(Q_0)$.

\begin{theorem*}
Let $1 < p < \infty$ and $Q_0$ be a cube in $\R^n$. Then $M^d$ is bounded from $JN_p^d(Q_0)$ to $LJN_p^d(Q_0)$.
\end{theorem*}

In fact, in Theorem \ref{generaldyadicthm}, the argument from \cite{kinnunenmyyryläinen} is adapted to show analogous results for a general class of dyadic maximal operators (see Definition \ref{generaldyadicdef}), including the dyadic sharp and dyadic fractional maximal functions{, strengthening also a result in \cite{futaoyang}, where the boundedness of the dyadic fractional maximal operator was studied on $JN_p$ (and also $VJN_p$).} {Moreover, Theorem \ref{dyadicmaximalfunctiontheorem} contains an improvement of results in \cite{futaoyang,kinnunenmyyryläinen} concerning the action of dyadic maximal operators on functions that are only assumed to be in $L^1/\R$.}
See Definition \ref{sharpdef} and the beginning of Section 5 for the definitions of the sharp and fractional maximal functions.

Surprisingly, in contrast to the dyadic case, the Hardy-Littlewood maximal function is not bounded on $JN_p$.  This was first observed by the third author.  Here (see Theorem \ref{thm:non-boundedness}) we show that this fails even when the domain is reduced to $LJN_p$, or when considering the sharp maximal function $f^\sharp$.

\begin{theorem*}
Let $1<p<\infty$ and $Q_0$ be a cube in $\R^n$. There exists a function $g\in LJN_p(Q_0)$ such that $Mg\not \in JN_p(Q_0)$ and $g^\sharp\not \in JN_p(Q_0)$.
\end{theorem*}

The one-dimensional example can be found in Theorem~\ref{thm:non-boundedness}. Extending this example to a cube in $\R^n$ then follows by applying \cite[Proposition 4.1]{dafnihytönenkorteyue}, noting that maximal operators behave as expected with respect to the trivial extension.

In Section 2, the various John-Nirenberg spaces alluded to above are defined and some preliminary properties are shown, including relationships between the spaces. Section 3 contains examples that demonstrate the non-triviality of certain spaces and proper inclusions. The fourth section considers the relationship between maximal functions and John-Nirenberg spaces, while Section 5 considers their dyadic counterparts.

\section{Definitions and preliminary results}

For a measurable subset $E \subseteq \mathbb{R}^n$, we denote by $\chi_{E}$ its characteristic (indicator) function and by $|E|$ its Lebesgue measure. When $0<|E|<\infty$ and $f\in L^1(E)$, we denote the integral average of $f$ over $E$ by
\begin{equation*}
f_E
:= \fint_E f
:= \frac{1}{|E|} \int_E f.
\end{equation*}

If $Q$ is a cube, we denote by $\ell(Q)$ its side length. For any $r > 0$, we denote by $rQ$ the cube with the same center as $Q$ but with side length $r \cdot \ell(Q)$. All cubes $Q \subset \mathbb{R}^n$ are assumed to have edges that are parallel to the coordinate axes and have $0 < \ell(Q) < \infty$. Cubes are not prescribed to be open or not, but, when considering cubes to be disjoint, we take this to refer to their interiors. Likewise, when considering cubes to be overlapping, we mean that the intersection has positive measure.

Throughout this paper, we let $1<p<\infty$ and use $c_p$ to denote a generic constant depending on $p$. Also, we take $\Omega \subseteq \R^n$ to be nonempty, open and connected, and we restrict ourselves to functions taking on values in $[-\infty,\infty]$. In particular, $\Omega$ need not have finite measure; however, $\Omega$ will sometimes be specified as being a cube or all of $\R^n$.

\begin{definition}
For a function $f \in L_{\text{loc}}^1(\Omega)$, we say that $f \in BMO(\Omega)$ if
\begin{equation*}
\|f\|_{BMO(\Omega)}
:= \sup_{Q \subseteq \Omega} \fint_Q |f-f_Q| 
< \infty,
\end{equation*}
where the supremum is taken over all cubes $Q\subseteq\Omega$. Likewise, we say that $f \in BLO(\Omega)$ if
\begin{equation*}
\|f\|_{BLO(\Omega)}
:= \sup_{Q \subseteq \Omega} \fint_Q [f - \essinf_{Q} f]
< \infty,
\end{equation*}
where the supremum is taken over all cubes $Q\subseteq\Omega$.
\end{definition}

By an application of the triangle inequality, for any cube $Q$ and constant $c$, we have that
\begin{equation}
    \label{eq:oscillationconst}
\fint_{Q}|f - f_Q|  \leq 2 \fint_{Q}|f - c| . 
\end{equation}
The oscillation on the right-hand side is minimized when $c = m$ is a median value of $f$ on $Q$, and therefore 
\begin{equation}
    \label{eq:median}
\fint_{Q}|f - m| \le \fint_{Q}|f - f_Q|. 
\end{equation}
By a median value of $f$ on $Q$, we mean a (possibly non-unique) number $m$ such that $|\{x \in Q : f(x) < m \}|\leq \tfrac12 |Q|$ and $|\{x \in Q : f(x) > m \}|\leq \tfrac12 |Q|$.
If $c=\essinf_{Q}f\in\R$, then 
\begin{equation}
    \label{eq:oscillationlower}
\fint_{Q}|f - f_Q| \leq 2 \fint_{Q}|f - \essinf_{Q}f| = 2
\left( f_Q - \essinf_{Q} f \right).
\end{equation}
From here, it follows that $BLO(\Omega)\subseteq BMO(\Omega)$.

Although $BLO(\Omega)$ is closed under addition and scalar multiplication by a nonnegative constant, if $f\in BLO(\Omega)$, it need not be true that $-f\in BLO(\Omega)$. For example, $-\log|x|\in BLO(\R)$ while $\log|x|\not\in BLO(\R)$. In addition, this example shows that $BLO(\Omega)\subsetneq BMO(\Omega)$.  Moreover, for a function in $BMO(\Omega)$, being bounded below is neither necessary nor sufficient for belonging to $BLO(\Omega)$, as can be seen by the functions
$-\log|x|$ and $\log_+\!|x|:=\max(\log|x|,0)$. The space  of $BMO$ functions on $\R^n$ that are bounded below has connections to commutators (see \cite{Amiran}).

On the other hand, a monotone decreasing function $f$ in $BMO((0,\infty))$ is in $BLO((0,\infty))$.  To see this, it suffices to note that for an interval $I = (a,b) \subset (0,\infty)$, denoting by $J$ the interval $(a, a + 2(b-a))$, we have that $f(b)$, being the value at the midpoint of $J$, is a median of $f$ on $J$ and therefore by \eqref{eq:median},
$$\fint_I [f - \essinf_{I} f]
\le \fint_I [f - f(b)]
\le 2 \fint_J |f - f(b)| \le 2\fint_J |f - f_J| \le 2\|f\|_{BMO((0,\infty))}.$$
This proof can be adapted to show that a monotone function $f$ that is essentially bounded below and in $BMO(I)$ for a finite interval $I$ is in $BLO(I)$.

\begin{definition}
We say that a function $f \in L_{loc}^1(\Omega)$ is in $JN_p(\Omega)$, the John-Nirenberg space, if
\begin{equation*}
\|f\|_{JN_p(\Omega)}^p
:= \sup \sum_i |Q_i| \left( \fint_{Q_i} |f-f_{Q_i}| \right)^p
< \infty,
\end{equation*}
where the supremum is over all countable (or finite) collections of pairwise disjoint cubes $Q_i \subseteq \Omega$.

If the supremum is instead over all countable (or finite) collections of pairwise disjoint dyadic cubes $Q_i \subseteq \Omega$, then we say that $f \in JN_p^d(\Omega)$, the dyadic John-Nirenberg space, and we denote the norm by $\|f\|_{JN_p^d(\Omega)}$.
\end{definition}

When $\Omega$ has finite measure, we have that for any collection of pairwise disjoint cubes $Q_i\subseteq\Omega$,
\begin{equation}
    \label{eq:JNp-BMO}
\sum_i |Q_i| \left( \fint_{Q_i} |f-f_{Q_i}| \right)^p
\leq |\Omega| \|f\|_{BMO(\Omega)}^p. 
\end{equation}
It follows that $BMO(\Omega)\subseteq JN_p(\Omega)$. Moreover, this inclusion is strict. When $\Omega$ contains a cube $Q$, any function in $L^p(\Omega)\setminus L^q(Q)$ for $q > p$ (for example $f(x)=x_1^{-1/q}$ when $Q =(0,1)^n$) is not in $BMO(\Omega)$, as can be verified by direct computation or by using the John-Nirenberg inequality for $Q$.  The fact that it is in $JN_p(\Omega)$ follows from the inclusion $L^p(\Omega)\subseteq JN_p(\Omega)$, which can be seen by applying \eqref{eq:oscillationconst} with $c=0$ and H\"older's inequality to get, for any collection of pairwise disjoint cubes,
\begin{equation}
\label{eq:Lp}
\begin{split}
\sum_i |Q_i| \left( \fint_{Q_i} |f-f_{Q_i}| \right)^p
&\leq \sum_i |Q_i| \left( 2|f|_{Q_i} \right)^p
\\
&\leq 2^p \sum_i \int_{Q_i}|f|^p
\leq 2^p \|f\|_{L^p(\Omega)}^p.
\end{split}
\end{equation}
The latter inequality also holds when $|\Omega| = \infty$. In fact, the stronger inequality 
$$\|f\|_{JN_p} \le 2 \|f\|_{L^p/\R}:= 2 \inf_{c \in \R} \|f - c\|_{L^p}$$
can be found in \cite[Chapter 2]{takalathesis}.

Note that in the infinite-measure case, the inclusion $BMO(\Omega)\subseteq JN_p(\Omega)$ need not hold. In fact, $L^\infty(\Omega)$ may not even be a subset of $JN_p(\Omega)$. For example, $\sin x\in L^\infty(\R)\setminus JN_p(\R)$.  

\begin{definition}
We say that a function $f \in L_{loc}^1(\Omega)$ is in $LJN_p(\Omega)$, the lower John-Nirenberg space, if
\begin{equation*}
\|f\|_{LJN_p(\Omega)}^p
:= \sup \sum_i |Q_i| \left( f_{Q_i} - \essinf_{Q_i} f \right)^p
< \infty,
\end{equation*}
where the supremum is over all countable (or finite) collections of pairwise disjoint cubes $Q_i \subseteq \Omega$.

If the supremum is instead over all countable (or finite) collections of pairwise disjoint dyadic cubes $Q_i \subseteq \Omega$, then we say that $f \in LJN_p^d(\Omega)$, the dyadic lower John-Nirenberg space, and we denote the norm by $\|f\|_{LJN_p^d(\Omega)}$.
\end{definition}

As with $BLO$, the sum of two $LJN_p$ functions is a $LJN_p$ function, and the $LJN_p$ property is preserved under multiplication by nonnegative constants, but not by negative constants.

The following proposition summarizes the relationships between $LJN_p$ and other spaces. This relationship depends on the domain.
When $\Omega$ is a cube, if $\essinf_{\Omega} f = - \infty$, then $f \notin LJN_p(\Omega)$. However, there still exist $L^p(\Omega)$ functions and $JN_p(\Omega)$ functions for which $\essinf_{\Omega} f = - \infty$.
Thus, when considering those $L^p$ functions that are in $LJN_p$, or examples of functions that belong to $JN_p \setminus LJN_p$, it is natural to exclude any functions for which $\essinf_{\Omega} f = - \infty$. 
Namely, we may restrict ourselves to functions that are essentially bounded below. 
We can take such functions modulo constants (since this preserves $L^p$) and consider $f - \essinf_{\Omega}f$, or just nonnegative functions.

In the unbounded setting, having $\essinf_{\Omega} f > - \infty$ is not sufficient  for $L^p$ functions to be in $LJN_p$ --- see Example \ref{example-Lp-not-LJNp}. However, we can show that if $f\in L^p(\R^n) \cap LJN_p(\R^n)$, we must have
$\essinf_{\R^n} f = 0$. Thus, in this setting, it is also natural to assume $f$ to be nonnegative.

\begin{proposition}
\label{propo-inclusions}
We have the following.
\begin{enumerate}
\item
$LJN_p(\Omega) \subsetneq LJN_p^d(\Omega) \subsetneq JN_p^d(\Omega)$.
\item
$LJN_p(\Omega) \subsetneq JN_p(\Omega)$.
\item 
If $f-\essinf_{\Omega}f \in L^p(\Omega)$ then $f \in LJN_p(\Omega)$.  In particular, 
$$\{f\in L^p(\Omega): f \ge 0\} \subsetneq LJN_p(\Omega).$$
\item
When $\Omega = Q$ is a cube and $f \in L^p(Q)$, then 
$$f\in LJN_p(Q) \iff \essinf_{Q}f > -\infty.$$
When $\Omega = \R^n$ and $f\in L^p(\R^n)$, then
$$f\in LJN_p(\R^n) \iff
\essinf_{\mathbb{R}^n} f = 0.$$
\item
If $\Omega$ has finite measure, $BLO(\Omega) \subsetneq LJN_p(\Omega)$. Moreover, $\|f\|_{LJN_p(\Omega)}\rightarrow \|f\|_{BLO(\Omega)}$ as $p\rightarrow\infty$. This may not hold if $\Omega$ has infinite measure.
\end{enumerate}
\end{proposition}

\begin{proof}
~
\begin{enumerate}
\item
The first inclusion follows by restricting the admissible collections of cubes, and the strictness is shown by Example \ref{original-dyadic-example}. Note that the example is in one dimension, but it can be extended to a general domain in higher dimensions by the arguments presented in \cite[Proposition 4.1]{dafnihytönenkorteyue} and \cite[Lemma 5.7]{takala}, which remain valid with the lower oscillation replacing the mean oscillation. This holds also for the other examples presented in this proof.

Using \eqref{eq:oscillationlower}, we get
$\|f\|_{JN_p^d(\Omega)} \leq 2 \|f\|_{LJN_p^d(\Omega)}$, which gives the second inclusion.
The strictness of this inclusion on a bounded interval $\Omega \subset \R$ is shown by the existence of a nonnegative monotone decreasing function $f \in JN_p^d(\Omega) \setminus LJN_p^d(\Omega)$, as constructed in Example \ref{dyadic-example-JNp-not-LJNp}.

\item
Here again, \eqref{eq:oscillationlower} gives
$\|f\|_{JN_p(\Omega)} \leq 2 \|f\|_{LJN_p(\Omega)}$.
The existence of a nonnegative function $f \in JN_p(\Omega) \setminus LJN_p(\Omega)$ is shown by Example \ref{exampleJNpnotLp}.

\item
Let $c = \essinf_\Omega f$ and suppose that $f-c \in L^p(\Omega)$. Then, similarly to \eqref{eq:Lp}, for any collection of pairwise disjoint cubes $Q_i \subseteq \Omega$, we have
\begin{equation*}
\sum_i |Q_i| \left( f_{Q_i} - \essinf_{y \in Q_i} f(y) \right)^p
\leq \sum_i |Q_i| \fint_{Q_i} (f - c)^p
\leq \int_\Omega (f - c)^p
\end{equation*}
and therefore $\|f\|_{LJN_p(\Omega)} \leq \|f - \essinf_\Omega f\|_{L^p(\Omega)}$. This implies the inclusion $\{f\in L^p(\Omega): f \ge 0\} \subseteq LJN_p(\Omega)$.
A nonnegative function $g \in LJN_p(\Omega) \setminus L^p(\Omega)$ is constructed in Example \ref{LJNpexample}, showing that this inclusion is strict, while an $L^p(\mathbb{R})$ function which is bounded below but not in $LJN_p(\R)$ can be found in Example \ref{example-Lp-not-LJNp}. 

\item
On a cube $Q$, the finiteness of the lower oscillation implies $\essinf_Q f > -\infty$, and $L^p(Q)$ is invariant under addition of constants, so for $f \in L^p(Q)$, 
\begin{align*} f\in LJN_p(Q) & \implies \essinf_{Q}f > -\infty \implies f - \essinf_Q f \in L^p(Q)\\ & \implies f\in LJN_p(Q).
\end{align*}

Suppose now that $f\in L^p(\R^n)$.
Let us denote the cube centered at origin with sidelength $R$ by $Q_R$. It follows from Hölder's inequality that $f_{Q_R} \to 0$ as $R \to \infty$, so in particular $\essinf_{\mathbb{R}^n} f \leq 0$.
On the other hand, if $\essinf_{\mathbb{R}^n} f < 0$, then there exist $\delta > 0$ and $R_0$ such that $\essinf_{Q_R} f \leq - \delta$ for every $R \geq R_0$. Thus $f_{Q_R} - \essinf_{Q_R} f \geq f_{Q_R} + \delta \to \delta$ as $R \to \infty$, so $|Q_R| \left( f_{Q_R} - \essinf_{Q_R} f \right)^p \to \infty$, which implies that $f \notin LJN_p(\R^n)$. Thus we conclude that if $f\in L^p(\R^n) \cap LJN_p(\R^n)$, then $\essinf_{\mathbb{R}^n} f = 0$.
On the other hand if $f\in L^p(\R^n)$ and $\essinf_{\mathbb{R}^n} f = 0$, it follows from part (3) of this proposition that $f \in LJN_p(\R^n)$.

\item
If $\Omega$ has finite measure, then for any collection of pairwise disjoint cubes $Q_i \subseteq \Omega$, we have
\begin{equation*}
\sum_i |Q_i| \left( f_{Q_i} - \essinf_{Q_i} f \right)^p
\leq |\Omega| \|f\|_{BLO(\Omega)}^p.
\end{equation*}
This shows that $\|f\|_{LJN_p(\Omega)} \leq |\Omega|^{1/p} \|f\|_{BLO(\Omega)}$
    and
    \[
    \limsup_{p\rightarrow\infty} \|f\|_{LJN_p(\Omega)}\leq\|f\|_{BLO(\Omega)}.
    \]
    For any cube $Q\subseteq \Omega$,
    \[
    \|f\|_{LJN_p(\Omega)}\geq |Q|^{1/p}[f_{Q} - \essinf_{Q} f],
    \]
    and so 
    \[
    \liminf_{p\rightarrow\infty} \|f\|_{LJN_p(\Omega)}\geq
    f_{Q} - \essinf_{Q} f.
    \]
    Taking a supremum, we get $\liminf_{p\rightarrow\infty} \|f\|_{LJN_p(\Omega)} \geq \|f\|_{BLO(\Omega)}$.

For the strictness of the inclusion, see the discussion following \eqref{eq:JNp-BMO}
for an example of a function $f \in JN_p(\Omega) \setminus BMO(\Omega)$. Since $f \in L^p(\Omega)$ and can be taken to be nonnegative, it is $LJN_p(\Omega)$ by part (3) above.  By the inclusion $BLO(\Omega)\subset BMO(\Omega)$, we therefore have $f \in LJN_p(\Omega) \setminus BLO(\Omega)$.

Example \ref{ex:trees} gives a nonnegative function $f \in BLO(\R)\setminus LJN_p(\R)$, showing the inclusion may fail when $|\Omega| = \infty$.
\qedhere
\end{enumerate}

\end{proof}

What can be said about part (4) of the proposition when $\Omega$ is a general domain?
Note that if there is a cube $Q \subset \Omega$ with $\essinf_Q f = \essinf_\Omega f$, then {$f \in LJN_p(\Omega)\implies f\in LJN_p(Q)\implies\essinf_\Omega f > - \infty$.}
More generally, for $f\in L^p(\Omega) \cap LJN_p(\Omega)$ and any collection $\{Q_k\}$ of pairwise disjoint cubes in $\Omega$, we have 
\begin{align*}
\left(\sum_k |Q_k| |\essinf_{Q_k}f|^p\right)^{1/p}
&\le \left(\sum_k |Q_k| |f_{Q_k} - \essinf_{Q_k}f|^p\right)^{1/p} + \left(\sum_k |Q_k| |f_{Q_k}|^p\right)^{1/p}
\\
&\le \|f\|_{LJN_p(\Omega)} + \|f\|_{L^p(\Omega)}.
\end{align*}
If there exists a sequence of cubes $Q_j \subset \Omega$ with $\lim_{j \to \infty} \essinf_{Q_j} f = \essinf_\Omega f$ and $\delta := \inf |Q_j| > 0,$ then for each $j$,
$$\delta|\essinf_{Q_j}f|^p \le  \left(\|f\|_{LJN_p(\Omega)} + \|f\|_{L^p(\Omega)}\right)^{p},$$
which means that
$$\essinf_{\Omega}f = \lim_{j \to \infty} \essinf_{Q_j}f \ge -\delta^{-1/p} \left(\|f\|_{LJN_p(\Omega)} + \|f\|_{L^p(\Omega)}\right) > -\infty.$$
For instance, this is possible if $\Omega$ is a strip.


\section{Non-triviality examples}

\begin{example}[A bounded function in $L^p\setminus LJN_p$.]
\label{example-Lp-not-LJNp}
Define $f : \mathbb{R} \to \mathbb{R}$ by
\begin{equation*}
f(x) := - \sum_{k=1}^{\infty} \chi_{(k-2^{-k},k)}(x).
\end{equation*}
Then, $f$ is bounded and $\|f\|_{L^p(\mathbb{R})} = 1$.
However, if we write $I_k := (k-1,k)$, then we get
\begin{equation*}
\|f\|_{LJN_p(\mathbb{R})}^p
\geq \sum_{k=1}^{\infty} |I_k| \left( f_{I_k} - \essinf_{ I_k} f \right)^p
= \sum_{k=1}^{\infty} \left( 1 - 2^{-k} \right)^p
= \infty.
\end{equation*}
\end{example}

\begin{example}[A nonnegative function in $BLO\setminus LJN_p$.]
\label{ex:trees}
Set
$$f := \sum_{i \in \Z} f_i, \quad f_i(x) := g(x - 2i), \quad g(x) := (-\log|x|)_+.$$
Since the maximum of two $BLO$ functions is in $BLO$, we have $g \in BLO(\R)$.  We claim $f \in BLO(\R)$ with 
$\|f\|_{BLO(\R)} \lesssim \|g\|_{BLO(\R)} + \|g\|_{L^1(\R)}$.  

To see this, consider an interval $I \subset \R$.  If $|I| \ge 1/2$, we can take an interval $J$ of the form $[2j - 1, 2k+1]$ for some integers $j\le k$ such that $J \supset I$ with $|J| \le |I| + 4 \le 9|I|$.  Then,
$$\fint_I (f - \essinf_I f) \le 9 \fint_J f = \frac{9}{2(k-j) + 2}\sum_{i = j}^k \int f_i = \frac{9(k-j+1)}{2(k-j+1)}\int g = \frac{9}{2} \|g\|_{L^1(\R)}.$$

If $|I| < 1/2$, then either $I \subset [2k - 1, 2k+1]$ for some $k \in \Z$, in which case the lower oscillation on $I$ is bounded by $\|f_k\|_{BLO(\R)} = \|g\|_{BLO(\R)}$, or $I$ is contained in $(2(k - 1) + 1/2, 2k-1/2)$ for some $k \in \Z$, in which case $f \le \log 2$ on $I$ so
$$\fint_I (f - \essinf_I f) \le \fint_I f \le \log 2 \lesssim \|g\|_{BLO(\R)}.$$

To see that $f \not\in LJN_p(\R)$, we take the collection $\{I_k\}_{k \in \Z}$, $I_k = [2k - 1, 2k+1]$, and note that $\essinf_{I_k} f = 0$ so
$$\sum_{k \in \Z}|I_k|\left(\fint_{I_k} (f - \essinf_I f)\right)^p = \sum_{k \in \Z}|I_k|^{1-p}\left(\int f_k\right)^p = \sum_{k \in \Z} 2^{1-p} \|g\|_{L^1(\R)}^p = \infty.$$
\end{example}

\begin{example}[A nonnegative monotone function in $LJN_p^d\setminus LJN_p$]
\label{original-dyadic-example}
The following function is taken from \cite[Proposition 3.1]{dafnihytönenkorteyue}, where it was given as an example in $JN_p^d\setminus L^p$. We use similar arguments to show it is in $LJN_p^d$.
 
Let $I_0 := (0,1)$.
For every positive integer $k$, define 
\begin{equation*}
f(x) := 2^{k/p} \text{ when } 2^{-k} \leq x < 2^{-k+1}.
\end{equation*}
Then, $f$ is nonnegative and monotone decreasing, and $f \notin L^p(I_0)$.
Thus, we also have $f \notin JN_p(I_0)$ and $f \notin LJN_p(I_0)$, see \cite[Theorem 2.1]{dafnihytönenkorteyue} and part (2) of Proposition \ref{propo-inclusions}.

If $I \subseteq I_0$ is a dyadic interval, then either $I \subseteq (2^{-k},2^{-k+1})$ for some positive integer $k$, or $I = (0,2^{-k+1})$ for some positive integer $k$. If $I \subseteq (2^{-k},2^{-k+1})$, then $|I| \left( f_I - \essinf_{I} f \right)^p = 0$ because $f$ is constant within $I$.
Thus, in any collection of pairwise disjoint dyadic intervals there exists at most one interval such that $|I| \left( f_I - \essinf_{ I} f \right)^p > 0$. In this case $I = (0,2^{-k+1})$, and then
\begin{equation}\label{eq:average-estimate}
|I| \left( f_I - \essinf_{I} f \right)^p
\leq |I| \left( \fint_I f \right)^p
= \left( 2^{-k+1} \right)^{1-p} \left( \sum_{j=k}^{\infty} 2^{-j} 2^{j/p} \right)^p
= C_p.
\end{equation}
Therefore, $f \in LJN_p^d(I_0)$.
\end{example}

\begin{example}[A nonnegative monotone function in $JN_p^d\setminus LJN_p^d$.]
\label{dyadic-example-JNp-not-LJNp}
Let $I_0 := (0,1)$.
For every integer $k \geq 2$, define
\begin{equation*}
f(x) := 2^{k/p} \text{ when } 2^{-k} - 2^{-2k} \leq x < 2^{-(k-1)} - 2^{-2(k-1)}.
\end{equation*}
Define also $f(x) := 0$ whenever $x \geq 1/4$.
Then, $f$ is monotone decreasing and nonnegative.

Let us look at the dyadic interval $I_k := (2^{-k},2^{-(k-1)})$, where $k$ is a positive integer. If $k=1$ or $k=2$, then $f$ is zero on the interval $I_k$. If $k \geq 3$, then we notice that
\begin{equation*}
2^{-k} - 2^{-2k} < 2^{-k} < 2^{-(k-1)} - 2^{-2(k-1)} < 2^{-(k-1)} \leq 2^{-(k-2)} - 2^{-2(k-2)}.
\end{equation*}
This means that, within the interval $I_k$, the function $f$ attains the value $2^{(k-1)/p}$ on an interval of length $2^{2-2k}$ and the function attains the value $2^{k/p}$ on an interval of length $2^{-k} - 2^{2-2k}$. Therefore,
\begin{align*}
\|f\|_{LJN_p^d(I_0)}^p
&\geq \sum_{k=1}^{\infty} |I_k| \left( f_{I_k} - \essinf_{ I_k} f \right)^p
\\
&= \sum_{k=3}^{\infty} 2^{-k} \left( 2^k \left( 2^{2-2k} \cdot 2^{(k-1)/p} + \left( 2^{-k} - 2^{2-2k} \right) 2^{k/p} \right) - 2^{(k-1)/p} \right)^p
\\
&= \left( 1 - 2^{-1/p} \right)^p \sum_{k=3}^{\infty} \left( 1 - 2^{2-k} \right)^p
= \infty.
\end{align*}
Thus, $f \notin LJN_p^d(I_0)$. 

To show that $f \in JN_p^d(I_0)$, let $\mathcal{J}$ be a collection of pairwise disjoint dyadic intervals in $I_0$ and let $I \in \mathcal{J}$. Then either $I \subseteq I_k$ for some positive integer $k$ or $I = 
(0,2^{-(k-1)})$ for some positive integer $k$.

If $I \subseteq I_k$ for $k=1$ or $k=2$, then $\fint_I |f - f_I| = 0$. Let us look at $I_k$ for some $k \geq 3$. Since the function $f$ is one constant on one side of $I_k$ and another constant on the other side, there exists at most one interval $I \in \mathcal{J}$ such that $I \subseteq I_k$ and $\fint_I |f - f_I| > 0$.
If $I$ is such a dyadic interval, then because $\{x \in I_k : f(x) = 2^{(k-1)/p}\}$ is also a dyadic interval, we get from the nesting property that $\{x \in I_k : f(x) = 2^{(k-1)/p}\} \subset I$.
Then $|I| = 2^j \cdot 2^{2-2k}$ for some $1 \leq j \leq k-2$ and thus  $|\{x \in I : f(x) = 2^{k/p}\}| = (2^j - 1) 2^{2-2k}$. Calculating 
\[
f_I=2^{-j}(2^j-1)2^{k/p} + 2^{-j}2^{(k-1)/p}
\]
and using the fact that 
\[
\fint_I |f-f_I| = \frac{2}{|I|}\int_{f>f_I} (f-f_I), 
\]
we get that
\[
\fint_I |f-f_I| = 2(2^{-2j})(2^j-1)(2^{k/p})(1-2^{-1/p})
\]
and so
\begin{align*}
|I| \left( \fint_I |f-f_I| \right)^p
&= (2^j)(2^{2-2k}) (2^p)(2^{-2jp})(2^j-1)^p(2^k)(1-2^{-1/p})^p\\
&= 2^{j(1-2p)} (2^{-k})(2^{p+2})  (2^j-1)^p(1-2^{-1/p})^p
\\
&\leq 2^3 ( 1-2^{-1/p} )^p 2^{-k}
= c_p 2^{-k}.
\end{align*}
Now suppose that $I = (0,2^{-(k-1)})$ for some positive integer $k$. There exists at most one such interval in the collection $\mathcal{J}$. Since $f(x) \leq 2^{k/p}$ for every $x \in I_k$ and for every positive integer $k$, we have the estimate
\[
|I| \left( \fint_I |f-f_I| \right)^p
\leq |I|^{1-p} \left( 2 \int_I f \right)^p
\leq 2^pC_p,
\]
where $C_p$ is the constant appearing in \eqref{eq:average-estimate}.

Therefore,
\begin{align*}
&\sum_{I \in \mathcal{J}} |I| \left( \fint_I |f-f_I| \right)^p
\\
\leq &\sup_{k \in \mathbb{Z}_+} 2^{-k+1} \left( \fint_{(0,2^{-k+1})} |f-f_{(0,2^{-k+1})}| \right)^p
+ \sum_{k=1}^{\infty} \sum_{ \substack{I \in \mathcal{J} \\ I \subseteq I_k} } |I| \left( \fint_I |f-f_I| \right)^p
\\
\leq & 2^pC_p + \sum_{k=3}^{\infty} c_p 2^{-k}
= c_p<\infty,
\end{align*}
showing that $f \in JN_p^d(I_0)$.
\end{example}

The following examples are based on the example constructed in \cite[Section 3]{dafnihytönenkorteyue}. For the convenience of the reader, we give the definition of that function here.

\begin{definition}
\label{originalexample}
For $i\geq 0$, we consider three sequences of real numbers, $\{l_i\}$, $\{d_i\}$, and $\{h_i\}$, which are defined by
\begin{equation*}
\begin{cases}
l_i &= 2^{- \left( i+\frac{1}{2} \right)^2} , \\
d_i &= 2^{-(i+1)^2}, \text{  and  } \\
h_i &= 2^{i^2/p}.
\end{cases}
\end{equation*}
We introduce the notation $\mathcal{D}$ to denote the dyadic subintervals of $[0,1)$ and use it as an index set in our construction.  
To any $I\in\mathcal{D}$ at level $i$, meaning it has length $2^{-i}$, we associate an interval $\hat{I}$ of length $l_i$.    
The locations of $\hat{I}$ are defined recursively. For $I^0 := [0,1)$, let $\hat{I^0}$ be an interval of length $l_0$. If $\hat{I}$ is already defined and $I'$ is the left (resp. right) half of $I$, let $\hat{I'}$ be the interval of length $l_{i+1}$ on the left (resp. right) side of $\hat{I}$ satisfying $\dist(\hat{I'}, \hat{I}) = d_i$. The placement of the intervals $\hat{I}$, which are not assumed to be dyadic, resembles that of the removed middle-thirds in the construction of the standard Cantor set. In what follows, we use the binary tree structure and terminology such as parent, child, descendent, and ancestor. Note that the branching of the tree corresponds to the left and right placement of the intervals $\hat{I}$.

\begin{basicfact}
    For two intervals $\hat{I}$ and $\hat{I'}$, either one is a descendent of the other or they have a common ancestor larger than both which lies between them. Therefore, any interval $J$ that intersects both will contain this larger interval. As a result, $J$ can only intersect a unique largest $\hat{I}$ (see \cite[Lemma 3.5]{dafnihytönenkorteyue}).
\end{basicfact}

For every $I\in\mathcal{D}$, we define the function $f^I = h_i \chi_{\hat{I}}$. Note that $f^I$ is supported on the closure of $\hat{I}$, not $I$.
Finally, we define the function $f$ as:
\begin{equation*}
f := \sum_{I\in\mathcal{D}} f^I.
\end{equation*}
\end{definition}

Intuitively, the function $f$ consists of “towers” of width $l_i$ and height $h_i$. On both sides of a tower, at distance $d_i$, there are two similar higher and narrower towers of width $l_{i+1}$ and height $h_{i+1}$. This construction continues indefinitely, with every tower at a given level $i$ having two towers of the next level $i + 1$ on both side at distance $d_i$. So there is one tower at level 0, two towers at level 1, 4 towers at level 2 etc.

In \cite[Proposition 3.2]{dafnihytönenkorteyue}, it was shown that $f \in JN_p \setminus L^p$ on any interval that contains the support of $f$.
It was also shown that the intervals $\hat{I}$ are disjoint and thus the functions $f^I$ have disjoint supports.
Indeed, given an interval of length $l_i$, its distance to any other interval is at least $\delta_i$, which is defined as the infimum of the distances between $\hat{I}$ at level $i$ and any descendant $\hat{I''}$ of $\hat{I}$. If we take, without loss of generality, $I'$ to be the left half of $I$, this distance is achieved by always choosing the descendants $I''$ of $I'$ on the right, so that $\hat{I''}$ gets closer and closer to $\hat{I}$. Hence,
\begin{equation*}
\delta_i
= d_i - d_{i+1} - l_{i+2} - d_{i+2} - l_{i+3} - ...
\end{equation*}
In \cite[Lemma 3.3]{dafnihytönenkorteyue}, it was shown that $\delta_i \geq \frac{1}{2} d_i$. {Note also that $\delta_i \leq d_i \leq l_i$.}
Similarly, we have a bound for $D_i$, the supremum of the distances from an interval $\hat{I}$ at level $i$ to any of its descendants. This distance is achieved by considering descendants always on the same side of $\hat{I}$:
\begin{equation*}
D_i
= d_i + l_{i+1} + d_{i+1} + l_{i+2} + d_{i+2} + l_{i+3} + ...
\end{equation*}
In \cite[Lemma 3.3]{dafnihytönenkorteyue}, it was shown that $D_i \leq 3 d_i$.
From this it follows that the support of $f$ is contained within an interval of length $l_0 + 2 D_0 \leq l_0 + 6 d_0 < 4$.

\begin{example}[A nonnegative function in $JN_p\setminus LJN_p$.]
\label{exampleJNpnotLp}
Consider the function $f$ defined above.
Let $\hat{I}$ be one of the intervals of length $l_i$ where $f$ has value $h_i$. For every such interval, we define the interval
\begin{equation*}
\tilde{I} := \frac{l_i + 2 \delta_i}{l_i} \hat{I},
\end{equation*}
meaning that $\tilde{I}$ has the same center as $\hat{I}$ but has side length $l_i + 2 \delta_i$. Note that the binary tree structure and terminology can apply to the intervals $\tilde{I}$ in the same way as $\hat{I}$. In particular, the Basic Fact from Definition \ref{originalexample} also applies to these intervals.

We claim that the intervals $\tilde{I}$ are pairwise disjoint.
Indeed, if $\tilde{I}$ and $\tilde{I'}$ are two such intervals such that $|\tilde{I}| \leq |\tilde{I'}|$, then either $\tilde{I}$ is a descendant of $\tilde{I'}$ or $I$ and $I'$ are disjoint.
In the first case, let's say $|I|=2^{-i}$ and $|I'|=2^{-k}$ for $i>k$. We have that $\dist(\tilde{I},\tilde{I'})=\dist(\hat{I},\hat{I'}) - \delta_i - \delta _k$. The lower bound for the distance between $\hat{I}$ and $\hat{I'}$ is obtained by taking the interval from the $(k+1)$th generation on the right side of $\hat{I'}$ and every subsequent interval on the left side of the previous interval to get closer and closer to $\hat{I'}$. Hence,
\begin{align}\label{eq: dist}
\dist(\tilde{I},\tilde{I'})& \geq
(d_{k} - d_{k+1} - l_{k+2} - d_{k+2} - l _{k+3} - ... - d_{i-1} - l_{i}) - \delta_{i} - \delta_{k}\nonumber \\
& =d_{k} -  \delta_{k} -   ( d_{k+1} + l_{k+2} + d_{k+2} + l _{k+3} + ... + d_{i-1} + l_{i}  )  - \delta_{i}\nonumber\\
& = D_{k+1} - ( d_{k+1} + l_{k+2} + d_{k+2} + l _{k+3} + ... + d_{i-1} + l_{i}  )  - \delta_{i}\nonumber\\
& =D_{i} - \delta_{i}>0. 
\end{align}

In the second case, we apply the Basic Fact to obtain the common ancestor corresponding to $I''\in\mathcal{D}$, which lies in between $\tilde{I}$ and $\tilde{I'}$. Then, by the previous case, they are disjoint from $\tilde{I''}$ and, therefore, disjoint from each other.

The disjointness of the intervals $\tilde{I}$ also means that $f$ is zero in $\tilde{I} \setminus \hat{I}$ and thus $\essinf_{ \tilde{I}} f = 0$.
Then, we get
\begin{align*}
\sum_{I\in\mathcal{D}} |\tilde{I}| \left( f_{\tilde{I}} - \essinf_{\tilde{I}} f\right)^p
&= \sum_{i=0}^{\infty} 2^i (l_i+2\delta_i) \left( \frac{h_i l_i}{l_i + 2\delta_i} \right)^p
\geq \sum_{i=0}^{\infty} 2^i (3 l_i)^{1-p} (h_i l_i)^p
\\
&= \sum_{i=0}^{\infty} 2^i 3^{1-p} 2^{-(i+1/2)^2} \left( 2^{i^2/p} \right)^p
= \sum_{i=0}^{\infty} 2^{-\frac{1}{4}} 3^{1-p}
= \infty.
\end{align*}
Here, the coefficient $2^i$ comes from the fact that there are that many distinct intervals $\hat{I}$ at level $i$. This shows that $f\notin LJN_p$ on any set that contains $\bigcup_{I\in\mathcal{D}}\tilde{I}$.
\end{example}

\begin{example}[A nonnegative function in $LJN_p\setminus L^p$.]
\label{LJNpexample}
Define the intervals $\hat{I}$ and $\tilde{I}$ the same way as in Definition \ref{originalexample} and the previous example.
For every interval $\tilde{I}$, we define the function $g^I = h_i \chi_{\tilde{I}}$, and define the function $g$ as:
\begin{equation*}
g := \sum_{I \in\mathcal{D}} g^I.
\end{equation*}
We also define $l_i$, $d_i$ and $h_i$ the same way as in Definition \ref{originalexample}.
Then, this function is well defined because the intervals $\tilde{I}$ are pairwise disjoint, as was explained in the previous example.
Essentially, this construction takes the previous example $f$ and fills in the zeros of that function so that the $LJN_p$ norm does not blow up.
Note that $0 \leq f \leq g$ pointwise and, therefore, $g \notin L^p$ on any set containing the support of $f$.

We claim that, for every $i \geq 0$, $\tilde{I}$ and the descendants of $\tilde{I}$ cover almost all of
\begin{equation*}
\frac{l_i + 2 D_i}{l_i} \hat{I}.
\end{equation*}
To see this claim, we use the fact that the intervals $\tilde{I}$ are pairwise disjoint and 
\begin{align*}
\sum_{I' \subseteq I} |\tilde{I'}|
&= \sum_{j=i}^{\infty} (l_j + 2 \delta_j) 2^{j-i} 
= \sum_{j=i}^{\infty} \left( l_j + 2 \left( d_j + l_{j+1} - \sum_{k=j+1}^{\infty} (l_k + d_k) \right) \right) 2^{j-i}
\\
&= \sum_{j=i}^{\infty} ( l_j + 2 d_j + 2 l_{j+1} ) 2^{j-i} - 2 \sum_{j=i}^{\infty} \sum_{k=j+1}^{\infty} (l_k + d_k) 2^{j-i}
\\
&= \sum_{j=i}^{\infty} ( l_j + 2 d_j ) 2^{j-i} + \sum_{j=i+1}^{\infty} l_j 2^{j-i} - 2 \sum_{k=i+1}^{\infty} \sum_{j=i}^{k-1} (l_k + d_k) 2^{j-i}
\\
&= l_i + 2d_i + 2 \sum_{j=i+1}^{\infty} (l_j + d_j) 2^{j-i} - 2 \sum_{k=i+1}^{\infty} (l_k + d_k) (2^{k-i}-1)
\\
&= l_i + 2d_i + 2 \sum_{k=i+1}^{\infty} (l_k + d_k)
= l_i + 2D_i
\end{align*}
by the definitions of $\delta_i$ and $D_i$. From the above claim, we conclude that, for every $i$,
\begin{equation}\label{eq:g}
g\geq h_i \;\text{almost everywhere on}\; \frac{l_i + 2 D_i}{l_i} \hat{I}.
\end{equation}
In particular, taking $i=0$ shows that $g\geq 1$ almost everywhere on
$\bigcup_{I\in\mathcal{D}}\tilde{I}$, which is the same set as $\frac{l_0 + 2 D_0}{l_0}\hat{I^0}$ except for a set of measure zero. Also, $g$ is zero outside $\bigcup_{I\in\mathcal{D}}\tilde{I}$.
We will show that $g\in LJN_p$ on any $\Omega\subseteq\R$.

Fix a collection of pairwise disjoint intervals $\mathcal{J}$ in $\Omega$ and let $J \in \mathcal{J}$. The set $\Omega$ will not come into the proof; all that matters is the relationship between $J$ and the intervals $\{\tilde{I}\}_{I\in\mathcal{D}}$. If $J$ does not intersect any of the intervals $\hat{I}$, then $g$ is constant on the interval $J$ and thus $g_J - \essinf_{ J} g = 0$.
Indeed, if $g$ is not constant on the interval $J$, then $J$ must intersect two intervals $\tilde{I}$ and $\tilde{I'}$ (or with $\tilde{I}$ and the complement of the support of $g$) and thus, assuming that $|I| \leq |I'|$, $J$ must contain all the descendants on one side of $\hat{I}$.
Therefore, let us assume that $J \cap \hat{I} \neq \varnothing$ for some $\hat{I}$. By the Basic Fact, there exists a unique largest such interval $\hat{I}$, and we will denote this association by $J=J_I$.
Also, because $g$ is constant in the interval $\hat{I}$, there exist for each ${I}$ at most two intervals $J \in \mathcal{J}$ such that $J=J_I$ and $g_J - \essinf_{y \in J} g(y) > 0$ (see \cite[Lemma 3.5]{dafnihytönenkorteyue}, where the notation $I_J$ is used to denote the association between $I$ and $J$).

Note that $J_I$ cannot overlap with any intervals $\tilde{I'}$ of a higher generation except for those intervals that are descendants of $\tilde{I}$, since the other case would contradict the Basic Fact and that $\hat{I}$ is the largest interval intersecting $J$. In what follows, we divide the intervals $J$ into cases depending on the extent of the intersection of $J$ with the descendents and ancestors of $I$. This will roughly correspond to the categories short, medium, and long from \cite{dafnihytönenkorteyue}, but here the definitions for these categories will be slightly different.

We can ignore the category short from \cite{dafnihytönenkorteyue}, which corresponds to $|J \setminus \hat{I}| \leq \delta_i$, since then $J\subseteq \tilde{I}$ so $g$ is constant in $J$, and $g_J - \essinf_{ J} g = 0$. Thus, let us assume that $|J \setminus \hat{I}| > \delta_i \geq d_i/2$.
We consider two cases:
\begin{enumerate}
\item[(a)]
\begin{equation*}
\essinf_{J} g = h_i\quad \text{(medium $J$)}
\end{equation*}
\item[(b)]
\begin{equation*}
\essinf_{J} g < h_i\quad \text{(long $J$)}
\end{equation*}
\end{enumerate}
Note that medium in \cite{dafnihytönenkorteyue} means that $|J\setminus \hat{I}|< 2D_i$. Here, if $J$ does not exceed $\hat{I}$ by more than $D_i$ on either side, then as previously observed in \eqref{eq:g}, $g\geq h_i$ almost everywhere on $J$, so $J$ would be medium by our terminology.

In case (a), $J$ overlaps only with $\tilde{I}$ and potentially some of the descendants of $\tilde{I}$.
 We will use the following estimate for the integral of $g$ over all the descendants of $\tilde{I}$:
\begin{equation}
\label{integraloverdescendants}
\sum_{I' \subsetneq I} \int_{\tilde{I'}} g
= \sum_{j=i+1}^{\infty} 2^{j-i} (l_j + 2 \delta_j) h_j
\leq 3 \sum_{j=i+1}^{\infty} 2^{j-i} l_j h_j
\leq c_p 2^{(i+1)^2(\frac{1}{p}-1)-i}.
\end{equation}
The proof is essentially the same as the proof of \cite[Lemma 3.4]{dafnihytönenkorteyue}.
Hence, using that $|J \setminus \hat{I}| > d_i/2$, we get
\begin{align*}
|J| \left( g_J - \essinf_{J} g \right)^p
&= |J|^{1-p} \left( \int_J (g(x) - h_i) dx \right)^p
\\
&\leq |J \setminus \hat{I}|^{1-p} \left( \sum_{I' \subseteq I} \int_{\tilde{I'}} (g(x) - h_i) dx \right)^p
\\
&\leq (d_i/2)^{1-p} \left( \sum_{I' \subsetneq I} \int_{\tilde{I'}} g(x) dx \right)^p
\\
&\leq 2^{p-1} 2^{-(i+1)^2(1-p)} \left( c_p 2^{(i+1)^2(\frac{1}{p}-1)-i} \right)^p
= c_p 2^{-ip}.
\end{align*}
Therefore,
\begin{align}\label{eq:medium}
\sum_{\substack{J \in \mathcal{J} \\ J \text{ medium } }} |J| \left( g_J - \essinf_{J} g \right)^p&=\sum_{\substack{I \in \mathcal{D} \\ J=J_I \text{ medium } }} |J_I| \left( g_{J_I} - \essinf_{J_I} g \right)^p\nonumber
\\&\leq \sum_{i=0}^{\infty} 2^i \cdot 2 \cdot c_p 2^{-ip}
= \sum_{i=0}^{\infty} c_p 2^{(1-p)i}
< \infty.
\end{align}
Here, the coefficient $2$ comes from the fact that for any interval $\hat{I}$ there are at most two intervals $J = J_I \in \mathcal{J}$ such that $g_J - \essinf_{J} g > 0$.

Now let us look at case (b). In this case, $J$ covers all of the descendants of $\hat{I}$ on at least one side of $\hat{I}$. Moreover, $J$ exceeds $\hat{I}$ by more than $D_i$ on one side, as otherwise we would be in case (a). Therefore, by the proof of \cite[Lemma 3.9]{dafnihytönenkorteyue}, long intervals have the Carleson property. As such, to obtain that $g \in LJN_p$, it suffices to show that $|J| \left( g_J - \essinf_{ J} g \right)^p \leq c_p 2^{-i}$ for a long interval $J = J_I$.

The fact that $J$ is long means that $J$ intersects $\tilde{I'}$ for some $|I'|> |I|$ but does not intersect $\hat{I'}$ by the choice of $I$. This and the Basic Fact imply that $I'$ must be an ancestor of $I$. Moreover, there can only be at most one such $\tilde{I'}$ on each side. The tree construction means that a parent is the closest ancestor on one side as everything between the parent and the child is the descendent of the child, as used in the calculation \eqref{eq: dist}. On the other side, $J$ could intersect the complement of the support of $g$ (in which case $\essinf_J g=0$) or another ancestor from an earlier generation (in which case $\essinf_J g=h_j$ for some $j<i-1$).

Thus, we divide the interval $J$ into four sets:
\begin{align*}
A &= \{x \in J : g(x)=\essinf_{J} g \},
\\
B &= \{x \in J : g(x) = h_{i-1} \},
\\
C &= \{x \in J : g(x)=h_i \}, \text{ and }
\\
D &= \{x \in J : g(x) > h_i \}.
\end{align*}
The set $A$ does not contribute to the $LJN_p$ norm, so it can be ignored.
Moreover, when $i=0$, $J$ must intersect the complement of the support of $g$ and, therefore, we can let $h_{-1} = 0$ and we will have $A=B$.
For $i\geq 1$, since $B$ is the intersection of $J$ with $\tilde{I'}$ for $I'$ the parent of $I$ and $J$ does not intersect $\hat{I'}$, we have that $|B| \leq \min\{|J|,\delta_{i-1}\}$. 
Also, we have that $|C| = |J \cap \tilde{I}| \leq \min \{|J|,|\tilde{I}|\}$ and the set $D$ contains only descendents of $\tilde{I}$.
Hence, for long intervals, we have
\begin{align*}
&\left(\int_{J}(g(x) - \essinf_{J} g)dx\right)^p\\
&= \bigg( \int_B (g(x) - \essinf_{J} g) dx
+ \int_C (g(x) - \essinf_{J} g) dx + \int_D (g(x) - \essinf_{J} g) dx \bigg)^p
\\
&\leq c_p\left[\left( \int_B g \right)^p + \left( \int_C g \right)^p + \left( \int_D g \right)^p\right]
\\
&\leq c_p\Bigg[\left( \min \left\{ |J|,\delta_{i-1}\right\}  h_{i-1} \right)^p + \left( \min \left\{ |J|,l_i + 2 \delta_i\right\} h_i \right)^p
 + \left( \sum_{I' \subsetneq I} \int_{\tilde{I'}} g \right)^p \Bigg],
\end{align*}
with the understanding that the first term vanishes when $i=0$.
Thus, using \eqref{integraloverdescendants} and the fact that $|J|\geq |J\setminus\hat{I}|\geq d_i/2$,
\begin{align*}
|J| \bigg( g_J - \essinf_{J} g \bigg)^p & = |J|^{1-p}\left(\int_{J}(g(x) - \essinf_{J} g)dx\right)^p\\
&\leq c_p\left[ \delta_{i-1} h_{i-1}^p + (l_i + 2 \delta_i) h_i^p + \left( \frac{d_i}{2} \right)^{1-p} \left( 2^{(i+1)^2(\frac{1}{p}-1)-i} \right)^p\right]
\\
&\leq c_p \left[d_{i-1} h_{i-1}^p + 3 l_i h_i^p + 2^{-(i+1)^2(1-p)} 2^{(i+1)^2(1-p)-ip}\right]
\\
&\leq c_p \left[2^{-i^2} 2^{(i-1)^2} +  2^{-i^2-i} 2^{i^2} +  2^{-ip}\right]\\
&= c_p \left[2^{-2i+1} + 2^{-i} + 2^{-ip}\right]
\leq c_p 2^{-i}.
\end{align*}
This gives us the condition for long intervals that allows us to make use of the Carleson property, as in \cite{dafnihytönenkorteyue}, to show that 
\[
\sum_{\substack{J \in \mathcal{J} \\ J \text{ long } }} |J| \left( g_J - \essinf_{J} g \right)^p
\leq c_p < \infty.
\]

Combining with the case of the medium intervals \eqref{eq:medium}, and noting that $\mathcal{J}$ was an arbitrary collection of pairwise disjoint intervals in $\Omega$, we conclude that $g \in LJN_p(\Omega)$.
\end{example}

\section{Maximal functions and \texorpdfstring{$LJN_p$}{}}

In this section, we consider the relationship between maximal functions and the spaces $JN_p$ and $LJN_p$. 

\begin{definition}
\label{maximaldef}
The uncentered (restricted) Hardy-Littlewood maximal function on $\Omega$ is defined for $f \in L_{loc}^1(\Omega)$ by
\begin{equation*}
M f(x) := M_\Omega f(x)
:= \sup_{Q \subset \Omega, Q \ni x} \;\fint_Q |f|,
\end{equation*}
where the supremum is over all cubes $Q \subseteq \Omega$ such that $x \in Q$.
If the supremum is instead over all dyadic cubes $Q \subseteq \Omega$ such that $x \in Q$, then we have the dyadic Hardy-Littlewood maximal function $M^d f$.
\end{definition}

As $M^df$ is calculated using a restricted class of cubes, $M^d f \leq M f$, and so $M^d$ inherits the boundedness of $M$ on $L^p$ and $L^{p,\infty}$ for $1<p\leq\infty$ and the weak-type boundedness from $L^1$ to $L^{1,\infty}$.

\begin{definition}
\label{sharpdef}
The uncentered (restricted) sharp maximal function on $\Omega$ is defined for $f \in L_{loc}^1(\Omega)$ by
\begin{equation*}
f^{\sharp}(x) := f_\Omega^{\sharp}(x) := \sup_{Q \subset \Omega, Q \ni x} \;\fint_{Q} |f-f_Q|,
\end{equation*}
where the supremum is taken over all cubes $Q \subseteq \Omega$ with $x \in Q$.
If instead the supremum is taken over all dyadic cubes $Q \subseteq \Omega$ with $x \in Q$, then we get the dyadic sharp maximal function $f^{d,\sharp}$.
\end{definition}

Taking $c=0$ in \eqref{eq:oscillationconst}, we see that $f^\sharp \leq 2Mf$, as well as for the dyadic analogues, and so the sharp maximal function again inherits the $L^p$ and weak-$L^p$ boundedness properties of $M$.

It is also true that $Mf\in BMO$ for any function $f\in BMO$ such that $Mf\not\equiv\infty$, see for instance \cite{bennettdevoresharpley, chiarenzafrasca}. This boundedness result was then improved in \cite{bennett}, where it was shown that, in fact, $Mf\in BLO$ for any such $f$. An analogous result holds for $M^d$, see \cite{osenkovskislavinvasyunin}, or with cubes replaced by more general shapes that have an engulfing property, see \cite{DGY}. 

The boundedness of maximal functions on John-Nirenberg spaces, however, is more delicate. It was shown in \cite{kinnunenmyyryläinen} that for any cube $Q_0\subset\R^n$, $M_{Q_0}^d$ is bounded on $JN^d_p(Q_0)$. We now prove that the corresponding result in the non-dyadic case is false. In fact, we show the stronger result that the Hardy-Littlewood maximal operator and the sharp maximal operator do not map $LJN_p$ to $JN_p$.

\begin{theorem}\label{thm:non-boundedness}
Let $\Omega\subseteq \R$.
There exists a nonnegative function $g \in LJN_p(\Omega)$ such that $M g \notin JN_p(\Omega)$ and $g^\sharp \notin JN_p(\Omega)$.
\end{theorem}

\begin{proof}
Our choice of $\Omega$ being an open, connected set means that it is an open interval, either bounded or unbounded. By a possible rescaling of the function $g$ in Example \ref{LJNpexample}, we may assume that $\Omega$ contains the support of $g$. It was shown that $g\in LJN_p(\Omega)$.
What remains to be shown is that $M g \notin JN_p(\Omega)$ and $g^\sharp \notin JN_p(\Omega)$.

We introduce a collection $\mathcal{J}$ of intervals $J\subset\Omega$ as follows. Fix $I\in \mathcal{D}$ with $i\geq 2$. Let $\hat{I'}$ be the parent of $\hat{I}$ so that $\hat{I'}$ has length $l_{i-1}$ and the distance between $\hat{I}$ and $\hat{I'}$ is $d_{i-1}$. To each such $I$, we associate an interval $J\in\mathcal{J}$ of length $2(l_i + 2 D_i)$ which lies in $\tilde{I'}$ touching the endpoint that is closest to $\hat{I}$ (see Figure \ref{maksimaalikuva}). A calculation, using \cite[Lemma 3.3]{dafnihytönenkorteyue}, shows that $|J| \leq \frac{1}{2} |\tilde{I'}|$, and so $J$ is indeed contained in $\tilde{I'}$, and so $g=h_{i-1}$ on $J$, and its distance to $\hat{I}$ is $d_{i-1}-\delta_{i-1}=D_i$. Moreover, the intervals in $\mathcal{J}$ are pairwise disjoint since the intervals $\tilde{I}$ are also pairwise disjoint.

\begin{figure}[ht]
\centering
\begin{tikzpicture}
\draw[black,->] (-5.1,0) -- (4.2,0);
\draw[black,->] (-5,-0.1) -- (-5,6.2) ;

\draw[black, thick] (-3,1)--(4,1);
\draw[gray] (4,0)--(4,1);
\draw[gray] (-3,0)--(-3,1);
\draw[dotted,gray] (-1.3,0)--(-1.3,1);
\draw[dotted,gray] (2.3,0)--(2.3,1);

\draw (-5.1, 1)--(-4.9,1);
\draw (-5,1) node[left] {$h_{i-1}$};
\draw[dotted,gray] (-5,1)--(1.68,1);


\draw[black, thick] (-3.3,2.4)--(-3.8,2.4);
\draw[gray] (-3.3,0)--(-3.3,2.4);
\draw[gray] (-3.8,0)--(-3.8,2.4);

\draw (-5.1, 2.4)--(-4.9,2.4);
\draw (-5,2.4) node[left] {$h_i$};
\draw[dotted,gray] (-5,2.4)--(-3.8,2.4);


\draw[black, thick] (-3.9,6)--(-3.95,6);
\draw[gray] (-3.9,0)--(-3.9,6);
\draw[gray] (-3.95,0)--(-3.95,6);

\draw[black, thick] (-3.2,6)--(-3.15,6);
\draw[gray] (-3.2,0)--(-3.2,6);
\draw[gray] (-3.15,0)--(-3.15,6);

\draw (-5.1, 6)--(-4.9,6);
\draw (-5,6) node[left] {$h_{i+1}$};
\draw[dotted,gray] (-5,6)--(-3.2,6);

\draw [yshift=-0.2cm,decorate,decoration={brace,amplitude=6pt,mirror},xshift=0.4pt,yshift=-0.4pt](-1.3,0) -- (2.3,0)
node[black,midway,yshift=-0.6cm] { $l_{i-1}$}
node[black,midway,yshift=1.6cm] {$\tilde{I'}$};

\draw [yshift=-0.2cm,decorate,decoration={brace,amplitude=6pt,mirror},xshift=0.4pt,yshift=-0.4pt](2.3,0) -- (4,0)
node[black,midway,yshift=-0.6cm] { $\delta_{i-1}$};

\draw [yshift=-0.2cm,decorate,decoration={brace,amplitude=6pt,mirror},xshift=0.4pt,yshift=-0.4pt](-3.8,0) --(-3.3,0) node[black,midway,yshift=-0.6cm] { $l_i + 2 \delta_i$}
node[black,midway,yshift=3cm] {$\tilde{I}$};

\draw (-3,-0.1)--(-3,0.1);
\draw (-0.8,-0.1)--(-0.8,0.1);

\draw
[yshift=-0.5cm,decorate,decoration={brace,amplitude=6pt,mirror},xshift=0.4pt,yshift=-0.4pt](-3,0) --(-0.8,0)
node[black,midway,yshift=-0.6cm]{$J$};

\end{tikzpicture}

\caption{The intervals $\tilde{I}$, $\tilde{I'}$ and $J$. Only three generations ($i-1$, $i$, and $i+1$) of $g$ are shown. The figure is not drawn to scale.}

\label{maksimaalikuva}
\end{figure}
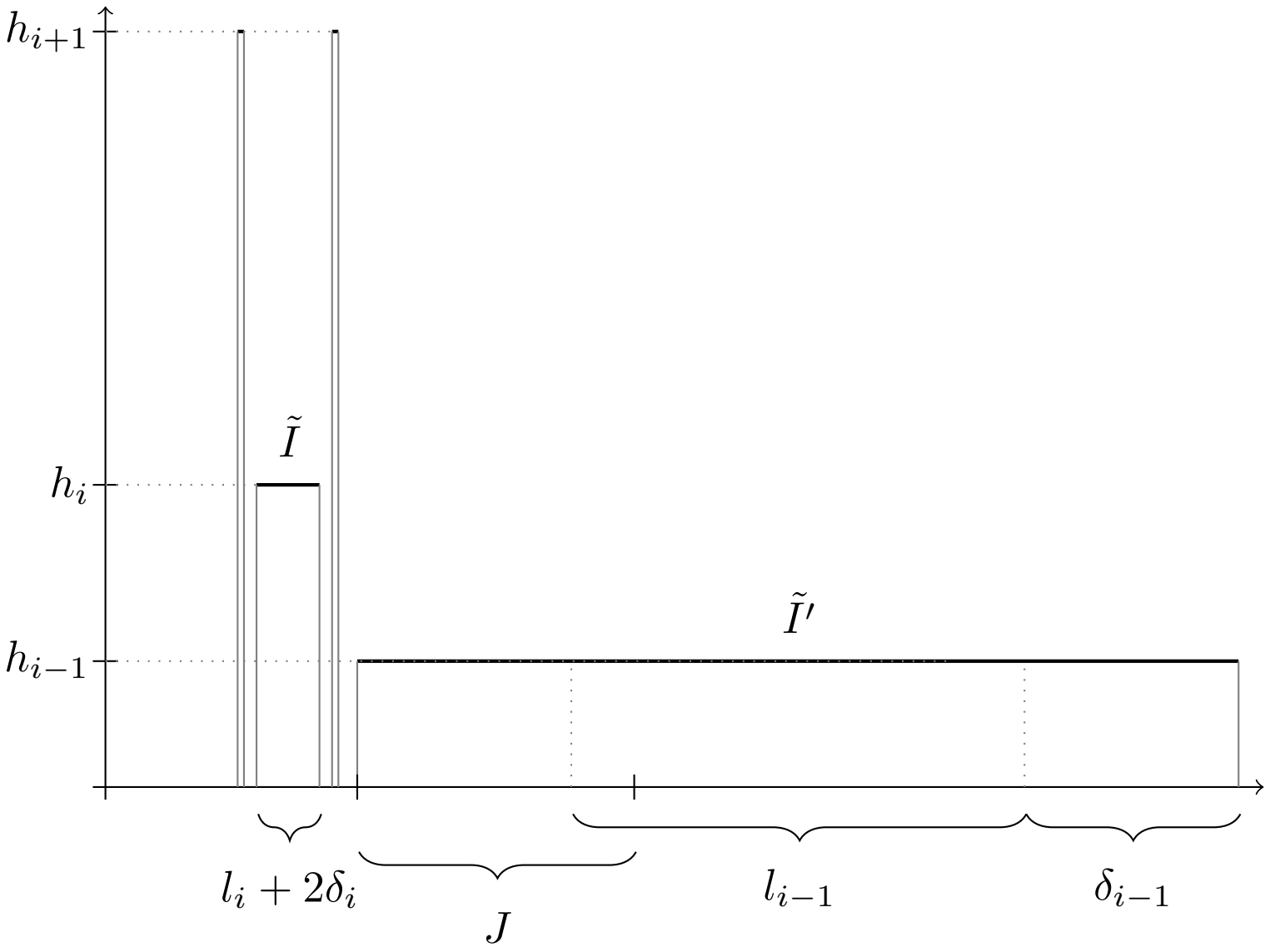

Let us make a change of variable such that $J = [0,2(l_i+2D_i)]$ and assume, without loss of generality, that $\hat{I}$ is on the left side of $J$.
We will obtain lower bounds for the maximal function $Mg$ and the sharp maximal function $g^{\sharp}$ on the leftmost third of $J$, which we denote by $J_1$.
For $x \in J_1$, we consider the interval $[-(l_i+2D_i),x]$. Since $L:=[-(l_i+2D_i),0]$ contains $\tilde{I}$ and none of its ancestors, $g\geq h_i$ on $L$. Also since $[0,x]$ is contained inside $\tilde{I}'$, we have $g=h_{i-1}$ inside $[0,x]$. Hence,
\begin{equation}\label{eq:lowerbound-maximal}
M g(x)
\geq \frac{h_i (l_i+2D_i)+h_{i-1}x}{l_i + 2D_i + x} \geq \frac{h_i (l_i+2D_i)}{l_i + 2D_i + x}
\geq \frac{3}{5} h_i,
\end{equation}
because $x\leq \frac{2}{3}(l_i+2D_i)$.

Similarly, for $x \in J_1$, we use the interval $K := [-(l_i+2D_i),l_i+2D_i]$, which contains $\tilde{I}$ and whose right endpoint is contained in $\tilde{I'}$. Note that $g_K\geq h_{i-1}$. 
If $g_K<h_i$, then
\[
\frac{1}{|K|} \int_K |g - g_K| \geq \frac{1}{|K|}\int_{-l_i-2D_i}^0 [h_i - g_K] +  \frac{1}{|K|}\int_0^{l_i+2D_i} [g_K-h_{i-1}]=\frac{1}{2}(h_i-h_{i-1}).
\]
If $g_K\geq h_i$, then 
\[
\frac{1}{|K|} \int_K |g - g_K| \geq  \frac{1}{|K|}\int_0^{l_i+2D_i} [h_i-h_{i-1}] = \frac{1}{2}(h_i-h_{i-1}). 
\]
Hence, we have
\begin{equation}\label{eq:lowerbound-sharp}
g^{\sharp}(x) \geq 
\frac{1}{2}(h_i - h_{i-1})\quad\text{for}\quad x\in J_1.
\end{equation}

Next, in contrast to \eqref{eq:lowerbound-maximal} and \eqref{eq:lowerbound-sharp}, we will obtain upper bounds for $Mg$ and $g^\sharp$ in the rightmost third of $J$, which we denote by $J_3$.
We will show that for some $i_0$, $0<\eps_1<\frac{3}{5}$ and $0<\eps_2<\frac{1}{2}$,
\begin{equation}\label{eq:epsilons}
    Mg(x) \leq \eps_1 h_i\quad\text{and}\quad g^\sharp(x) \leq \eps_2 (h_i-h_{i-1}), \quad \text{ whenever } i\geq i_0 \text{ and } x\in J_3.
\end{equation}

We combine this estimate for $Mg$ on $J_3$ with \eqref{eq:lowerbound-maximal}. 
If $(Mg)_J\leq \eps_1 h_i$, then
\[
\fint_{J} \left| M g - \left( M g \right)_{J} \right|\geq \frac{1}{|J|}\int_{J_1}(M g - \left( M g \right)_{J}) \geq  \frac{1}{3} \left(\frac{3}{5}h_i - \eps_1h_i\right). 
\]
Similarly, if $(Mg)_J\geq \frac{3}{5} h_i$, then 
\[
\fint_{J} \left| M g - \left( M g \right)_{J} \right|\geq \frac{1}{|J|}\int_{J_3}(\left( M g \right)_{J}-Mg) \geq   \frac{1}{3} \left(\frac{3}{5}h_i - \eps_1h_i\right). 
\]
Now, if $\eps_1 h_i<(Mg)_J<\frac{3}{5} h_i$, then
\begin{align*}
\fint_{J} \left| M g - \left( M g \right)_{J} \right|
&\geq \frac{1}{|J|}\int_{J_{1}} ( M g - (Mg)_J) + \frac{1}{|J|}\int_{J_{3}} ((Mg)_J-Mg)
\\
&\geq  \frac{1}{3} \left(\frac{3}{5}h_i - \eps_1h_i\right).
\end{align*}
Therefore,
\begin{align*}
\left\| Mg \right\|_{JN_p(\Omega)}^p
&\geq \sum_{J\in\mathcal{J}} |J| \left( \fint_{J} \left| M g - (M g)_{J} \right| \right)^p
\geq \sum_{i = i_0}^{\infty} 2^i 2(l_i + 2 D_i) h_i^p \left(\frac{1}{5}-\frac{\eps_1}{3}\right)^{p}
\\
&\geq 2 \left(\frac{1}{5}-\frac{\eps_1}{3}\right)^{p} \sum_{i = i_0}^{\infty} 2^i 2^{-(i+1/2)^2} 2^{i^2}
= \infty.
\end{align*}

Analogously, for the sharp maximal function, \eqref{eq:lowerbound-sharp} and \eqref{eq:epsilons} give, using a similar argument to that used for the maximal function above,
$$
\fint_J \left| g^{\sharp} - \left( g^{\sharp} \right)_J \right|
\geq \frac{1}{3} \left( \frac{1}{2}(h_i-h_{i-1}) - \eps_2(h_i-h_{i-1}) \right).
$$
Therefore, 
\begin{align*}
\left\| g^{\sharp} \right\|_{JN_p(\Omega)}^p
&\geq \sum_{J\in\mathcal{J}} |J| \left( \fint_{J} \left| g^{\sharp} - (g^{\sharp})_{J} \right| \right)^p \\ 
&\geq \sum_{i = i_0}^{\infty} 2^i 2(l_i + 2 D_i) (h_i - h_{i-1})^p \left( \frac{1}{6}-\frac{\eps_2}{3} \right)^p
\\&\geq 2 \cdot \left( \frac{1}{6}-\frac{\eps_2}{3} \right)^p \sum_{i = i_0}^{\infty} 2^i l_i \left(\frac{h_i-h_{i-1}}{h_i}\right)^p h_i^p
\\&\geq 2 \cdot \left( \frac{1}{6}-\frac{\eps_2}{3} \right)^p \min_{i\geq 2} \left(\frac{h_i-h_{i-1}}{h_i}\right)^p\sum_{i = i_0}^{\infty} 2^i 2^{-(i+1/2)^2}2^{i^2}
= \infty,
\end{align*}
where we have used that $\frac{h_i-h_{i-1}}{h_i}$ is bounded below. 

What remains to show is the existence of $\eps_1,\eps_2$ satisfying \eqref{eq:epsilons}. It suffices to show the same bounds for the mean and mean oscillation of $g$ over any interval $J'$ that intersects $J_3$. 
If $J'\subseteq\tilde{I'}$, which resembles the short case in Example \ref{LJNpexample}, then $\fint_{J'} g = h_{i-1} \leq \eps_1 h_i$ for sufficiently large $i$, where we can take $\eps_1 \geq \frac{1}{2}$ and $i_0 \geq (p+1)/2$, and $\fint_{J'} |g-g_{J'}| = 0 \leq \eps_2 (h_i-h_{i-1})$ for any choice of $\eps_2$. 

Now assume that $J'$ is not contained in $\tilde{I'}$. Since $J'$ contains a point outside $\tilde{I'}$, which is further than $\delta_{i-1}$ from $\hat{I'}$, this implies that $J'$ must intersect an interval $\hat{K}$ for some $K\in\mathcal{D}$.
By the Basic Fact, there exists a unique largest such $\hat{K}$, say of length $l_k$. We have two cases, $0\leq k \leq  i-1$ or $k\geq i$.

We begin with the case $0\leq k \leq i-1$, which will resemble the long case in Example \ref{LJNpexample}. We claim that $|J'|\geq \frac{1}{3} \delta_{k}\geq \frac{1}{6} d_{k}$, if $i \geq 3$. If $k=i-1$, then by the Basic Fact, $\hat{K}=\hat{I'}$ and, therefore, $|J'|\geq \delta_{i-1} - |J|=  \delta_{i-1} - 2(l_i+2D_i) \geq \frac{1}{3} \delta_{i-1} = \frac{1}{3} \delta_k$, where we used that $i \geq 3$.
If $k<i-1$, the fact that $\tilde{K}$ is disjoint from $\tilde{I'}$ means that the portion of $J'$ outside $\hat{K}$ exceeds $\delta_k$. Thus, $|J'|\geq \delta_{k}$.

If $J'$ intersects $\tilde{I''}$ for some $I''$ of level $j\geq i$, then by the Basic Fact and the choice of $\hat{K}$, it must be that $\tilde{I''}$ is a descendent of $\tilde{K}$. We know that there are $2^{j-k}$-many such intervals. Hence,
\begin{align*}
\int_{J'} g
&= \sum_{j=0}^{\infty} |\{x \in J' : g(x) = h_j\}| h_j
\\
&\leq \sum_{j=0}^{i-1} |\{x \in J' : g(x) = h_j\}| h_{j} + \sum_{j=i}^{\infty} 2^{j-k} (l_j + 2 \delta_j) h_j
\\
&\leq |\{x \in J' : g(x) \leq h_{i-1}\}| h_{i-1} + c_p 2^{i^2(\frac{1}{p}-1)-k}
\leq |J'| h_{i-1} + c_p 2^{i^2(\frac{1}{p}-1)-k},
\end{align*}
where we used \eqref{integraloverdescendants}.
Therefore,
\begin{align*}
\fint_{J'} g
&\leq \frac{|J'| 2^{(i-1)^2/p} + c_p 2^{-k} 2^{i^2(\frac{1}{p}-1)}}{|J'|}
\leq 2^{(i-1)^2/p} + c_p \frac{2^{-k} 2^{i^2(\frac{1}{p}-1)}}{d_{k}}
\\
&= 2^{(i-1)^2/p} + c_p 2^{k^2+k} 2^{i^2(\frac{1}{p}-1)}
\leq c_p 2^{i^2/p-2i/p} + c_p 2^{i^2-i} 2^{i^2(\frac{1}{p}-1)}\\
& = c_p (2^{-2i/p} + 2^{-i})h_i
\leq \frac{1}{3} h_i,
\end{align*}
where the last inequality is true if $i$ is large enough.
Similarly, for the sharp maximal function, using that $\frac{h_i}{(h_i-h_{i-1})}$ is bounded above, for large enough $i$,
\[
\fint_{J'} |g-g_{J'}|
\leq 2 g_{J'}
\leq 2 c_p (2^{-2i/p} + 2^{-i}) \frac{h_i}{h_i - h_{i-1}} (h_i - h_{i-1})
\leq \frac{1}{3} (h_i-h_{i-1}).
\]
These results show that for the case $k\leq i-1$, it suffices to take any $\eps_1 \geq \frac{1}{3}$ and $\eps_2 \geq \frac{1}{3}$.

Now let us assume that $k \geq i$, which means that $J'$ does not intersect $\hat{I'}$ or any of its ancestors. Since it intersects $\tilde{I'}$, the Basic Fact implies that $\tilde{K}$ and all other $\tilde{I''}$ that intersect $J'$ such that $|I''| \leq |I|$ must be either the child $\tilde{I}$ of $\tilde{I'}$ or a descendent of $\tilde{I}$. In this sense, this resembles the medium case in Example \ref{LJNpexample}.
Note that $|J' \setminus \tilde{I}|\geq |J'\cap J|\geq \frac{2}{3}|J| = \frac{4}{3}(l_i + 2 D_i) \geq \frac{4}{3}l_i$ and, therefore, $|J' \cap \tilde{I}| = |J'| - |J' \setminus \tilde{I}| \leq |J'| - \frac{4}{3}l_i$, but also $|J' \cap \tilde{I}| \leq |\tilde{I}|\leq l_i+2d_i$.
Thus, we have
\begin{align*}
\int_{J'} g
&\leq |\{x \in J' : g(x) \leq h_{i-1}\}| h_{i-1} + |J' \cap \tilde{I}| h_i + \sum_{j=i+1}^{\infty} 2^{j-i} (l_j + 2 \delta_j) h_j
\\
&\leq |J'| h_{i-1} + \min \left\{ |J'| - \frac{4}{3} l_i , l_i + 2 d_i \right\} h_i + c_p 2^{(i+1)^2(\frac{1}{p}-1)-i}
\\
&:= A + B + C.
\end{align*}
Here we again used \eqref{integraloverdescendants}.
For $A$, we have
\begin{equation}\label{eq:A}
\frac{A}{|J'| h_i}
= \frac{h_{i-1}}{h_i}
= 2^{\frac{1-2i}{p}}
\xrightarrow[i \to \infty]{} 0.
\end{equation}
Similarly, for $C$, we have
\begin{equation}\label{eq:C}
\frac{C}{|J'| h_i}
\leq \frac{c_p 2^{(i+1)^2(\frac{1}{p}-1)-i}}{\frac{4}{3} l_i h_i}
= c_p \frac{2^{-i} 2^{(\frac{1}{p}-1)(i^2+2i)}}{2^{-i^2-i} 2^{i^2/p}}
= c_p 2^{(\frac{1}{p}-1)2i}
\xrightarrow[i \to \infty]{} 0.
\end{equation}
For $B$, we have instead that
\begin{equation*}
\frac{B}{|J'| h_i}
= \frac{\min \left\{ |J'| - \frac{4}{3} l_i , l_i + 2 d_i \right\}}{|J'|}
\leq \frac{3 l_i + 6 d_i}{7 l_i + 6 d_i}
\xrightarrow[i \to \infty]{} \frac{3}{7}.
\end{equation*}
These estimates imply that if $i$ is large enough, then
\begin{equation*}
\fint_{J'} g
\leq \frac{1}{|J'|} (A+B+C)
= h_i \left( \frac{A}{|J'|h_i} + \frac{B}{|J'|h_i} + \frac{C}{|J'|h_i} \right)
\leq \varepsilon_1 h_i,
\end{equation*}
assuming that $\varepsilon_1 > 3/7$.

Then, because $g_{J'} < h_i$, we have for the sharp maximal function
\begin{align}
\nonumber
\int_{J'} |g-g_{J'}|
&= \int_{J' \cap \tilde{I}} |g-g_{J'}| + \int_{\{x \in J' : g(x) < h_i\}} |g-g_{J'}| + \int_{\{x \in J' : g(x) > h_i\}} |g-g_{J'}|
\\
\nonumber
&\leq |J' \cap \tilde{I}| (h_i - g_{J'}) + |J' \setminus \tilde{I}| (h_{i-1} + g_{J'}) + \sum_{I' \subsetneq I} \int_{\tilde{I'}} g
\\
&= |J' \cap \tilde{I}| h_i + ( |J' \setminus \tilde{I}| - |J' \cap \tilde{I}|) g_{J'} + |J' \setminus \tilde{I}| h_{i-1} + \sum_{I' \subsetneq I} \int_{\tilde{I'}} g.
\label{sharpestimate}
\end{align}
For the final two terms, we notice that, using \eqref{integraloverdescendants},
\begin{align*}
\frac{1}{|J'|h_i} \left( |J' \setminus \tilde{I}| h_{i-1} + \sum_{I' \subsetneq I} \int_{\tilde{I'}} g \right)
&\leq \frac{h_{i-1}}{h_i} + \frac{c_p 2^{(i+1)^2(\frac{1}{p}-1)-i}}{\frac{4}{3} l_i h_i}
\\
&= 2^{(1-2i)/p} + \frac{c_p 2^{(i+1)^2(\frac{1}{p}-1)-i}}{2^{-i^2-i} 2^{i^2/p}}
\xrightarrow[i \to \infty]{} 0.
\end{align*}
For the first two terms in \eqref{sharpestimate}, we have instead that
\begin{align*}
|J' \cap \tilde{I}| h_i + ( |J' \setminus \tilde{I}| - |J' \cap \tilde{I}|) g_{J'}
&\leq |J' \cap \tilde{I}| h_i
\\
&+ \frac{|J' \setminus \tilde{I}| - |J' \cap \tilde{I}|}{|J'|} (A + |J' \cap \tilde{I}| h_i + C)
\\
&\leq 2 \frac{|J' \cap \tilde{I}| |J' \setminus \tilde{I}|}{|J'|} h_i + A + C.
\end{align*}
Dividing this by $|J'| h_i$, and using that $0<|J' \cap \tilde{I}| \leq l_i+2d_i \leq \frac{4}{3}l_i\leq |J' \setminus \tilde{I}|$ and that
\begin{equation*}
\frac{xy}{(x+y)^2}
\leq \frac{ab}{(a+b)^2}\quad\text{whenever} \quad 0 < x \leq a \leq b \leq y,
\end{equation*}
we get
\begin{align*}
\frac{2 |J' \setminus \tilde{I}| \cdot |J' \cap \tilde{I}|}{|J'|^2} + \frac{A+C}{|J'| h_i}
&\leq \frac{2 \cdot \frac{4}{3} l_i (l_i + 2 d_i) }{( \frac{4}{3} l_i + l_i + 2 d_i )^2} + \frac{A+C}{|J'| h_i}
\\
&= \frac{\frac{8}{3} (1 + \frac{2 d_i}{l_i})}{(\frac{7}{3} + \frac{2 d_i}{l_i})^2} + \frac{A+C}{|J'| h_i}
\xrightarrow[i \to \infty]{} \frac{24}{49}.
\end{align*}
To get the limit we used \eqref{eq:A} and \eqref{eq:C}, and the fact that $\frac{d_i}{l_i} \to 0$ as $i \to \infty$.

In conclusion, if $i$ is large enough, then
\begin{align*}
\fint_{J'} |g-g_{J'}|
&\leq \frac{1}{|J'|} \left( |J' \cap \tilde{I}| h_i + ( |J' \setminus \tilde{I}| - |J' \cap \tilde{I}|) g_{J'} + |J' \setminus \tilde{I}| h_{i-1} + \sum_{I' \subsetneq I} \int_{\tilde{I'}} g \right)
\\
&\leq \varepsilon_2 h_i,
\end{align*}
assuming that $\varepsilon_2 > 24/49$.
These results show that for the case $k\geq i$, it suffices to take $\eps_1>\frac{3}{7}$ and $\eps_2>\frac{24}{49}$.

Therefore, we have shown that for taking $i$ sufficiently large, \eqref{eq:epsilons} will hold with $\eps_1=\frac{1}{2}$ and $\eps_2=\frac{49}{100}$ as $\frac{1}{3} < \frac{3}{7} < \frac{1}{2} < \frac{3}{5}$ and $\frac{1}{3} < \frac{24}{49} < \frac{49}{100} < \frac{1}{2}$.
\end{proof}

Lemma 2 in \cite{bennett} implies that, when $\Omega$ is either a cube or all of $\R^n$, a {nonnegative} function $f\in L^1_{\loc}(\Omega)$ is in $BLO(\Omega)$ if and only if $M f - f \in L^{\infty}(\Omega)$. One can extend this characterization to functions that are not nonnegative but bounded below.
It is natural to ask whether analogous characterizations exist for $LJN_p$ in terms of maximal functions. The following result shows that this is not the case; for instance, for any cube $Q\subset\R^n$, $M f - f \in L^{p}(Q)$ if and only if $f\in L^p(Q)$, while $M f - f \in L^{p}(\mathbb{R}^n)$ if and only if there is a nonnegative constant $c$ such that $f -c \in L^p(\mathbb{R}^n)$.

\begin{theorem}
Let $f \in L_{loc}^1(\Omega)$.
Then
\begin{equation*}
f-c \in L^p(\Omega) \text{ for some } c \geq 0
\implies M f - f \in L^p(\Omega)
\implies  M^d f - f \in L^p(\Omega).
\end{equation*}
Conversely, 
\[
M^df-f\in L^p(\Omega)\Longrightarrow f^{d,\sharp}\in L^p(\Omega)\quad\text{and}\quad Mf-f\in L^p(\Omega)\Longrightarrow f^{\sharp}\in L^p(\Omega).
\]
If $\Omega$ is a cube, then
$$
f \in L^p(\Omega) \iff M f - f \in L^p(\Omega) 
\iff M^d f - f \in L^p(\Omega).
$$
If $\Omega = \R^n$, then
$$
f-c \in L^p(\Omega) \text{ for some } c \geq 0
\iff M f - f \in L^p(\Omega).
$$
\end{theorem}

\begin{remark}
    If $\Omega$ is a general domain, then an analogue of the above equivalence holds whenever there is an appropriate version of the Fefferman-Stein inequality that holds for $\Omega$.
\end{remark}

\begin{proof}
If $f - c \in L^p(\Omega)$ for some $c \ge 0$, then $M(f-c) \in L^p(\Omega)$ and $0 \leq Mf - f \le M(f-c) - (f-c) \in L^p(\Omega)$ so the first implication follows.
Since $0 \leq M^d f - f \leq M f - f$ almost everywhere, we have $M^d f - f \in L^p(\Omega)$ if $M f - f \in L^p(\Omega)$.

For any cube $Q \subset \Omega$, we have that for any $x\in Q$, 
\[
\fint_Q |f-f_Q|
= 2 \fint_Q (f_Q-f)_+
\leq 2 \fint_Q [Mf-f]\leq 2 M(Mf-f)(x).
\]
This gives us the pointwise inequality $f^\sharp\leq 2M(Mf-f)$ on $\Omega$. If $Q$ is taken to be dyadic, it similarly holds that $f^{d,\sharp}\leq 2M^d(M^df-f)$. By the boundedness of $M$ and $M^d$ on $L^p(\Omega)$, we obtain that $f^\sharp$ and $f^{d,\sharp}$ are in $L^p(\Omega)$ if $Mf-f$ or $M^df-f$, respectively, are in $L^p(\Omega)$.

In order to obtain the equivalences, we require versions of the Fefferman-Stein inequality for $\Omega$ being a cube or $\R^n$. 
Beginning with $\Omega$ being a cube, by the local Fefferman-Stein inequality in \cite[Theorem 4.2]{kurkivähäkangas} with the choice $w \equiv 1$, we have $\|f-f_{\Omega}\|_{L^p(\Omega)} \lesssim \|f^{d,\sharp}\|_{L^p(\Omega)}$, completing the proof.

Finally, let $\Omega=\R^n$ and assume that $Mf-f \in L^p(\Omega)$.
Then $f^{\sharp}\in L^p(\Omega)$.
Let us denote the cube centered at origin with side length $R$ by $Q_R$.
For every point $x$, we have $Mf(x) \geq \limsup_{R \to \infty} |f_{Q_R}|$. Thus $\limsup_{R \to \infty} f_{Q_R} \neq \infty$ and $\liminf_{R \to \infty} f_{Q_R} \neq -\infty$, because otherwise $Mf$ would be identically infinite.
Also, for any $R'$ we have
\begin{equation}
\label{limsupliminf}
\limsup_{R \to \infty} f_{Q_R}
\leq \fint_{Q_{R'}} Mf
= \fint_{Q_{R'}} f + \fint_{Q_{R'}} [Mf-f].
\end{equation}
Jensen's inequality gives us that
\[
\fint_{Q_R}[M f-f]
\leq \left(\fint_{Q_R}|Mf-f|^p\right)^{1/p}
\leq |Q_R|^{-1/p}\|Mf-f\|_{L^p(\Omega)}\longrightarrow 0
\]
as $R\rightarrow\infty$ by the hypothesis that $Mf-f\in L^p(\Omega)$.
Thus by taking the limit inferior on both sides of \eqref{limsupliminf}, we conclude that $\limsup_{R \to \infty} f_{Q_R} \leq \liminf_{R \to \infty} f_{Q_R}$ and thus $f_{Q_R}$ converges as $R\rightarrow\infty$. Then we have
\begin{equation*}
c := \lim_{R \to \infty} f_{Q_R}
= \lim_{R \to \infty} (f-Mf)_{Q_R} + (Mf)_{Q_R}
\geq \lim_{R \to \infty} (f-Mf)_{Q_R}
= 0,
\end{equation*}
so in particular $c$ is nonnegative.
Because $(f-c)_{Q_R} \to 0$ as $R \to \infty$, we get from the Fefferman-Stein inequality in \cite{fujii}, by choosing $v = w \equiv 1$ and $\varphi(t) = t^p$, that
\begin{equation*}
\|f-c\|_{L^p(\Omega)}
\lesssim \|(f-c)^{\sharp}\|_{L^p(\Omega)}
= \|f^{\sharp}\|_{L^p(\Omega)}.
\end{equation*}
Thus, we conclude that $f-c\in L^p(\Omega)$.
\end{proof}

\section{Maximal functions in the dyadic setting}

\begin{definition}
\label{generaldyadicdef}
The dyadic (uncentered) $\varphi$-maximal function of $f \in L_{loc}^1(\Omega)$ is defined by 
\[
\Tphid f(x):=\Tphid_{\Omega}f(x) := \sup_{\substack{\text{dyadic}\,Q \subseteq \Omega \\Q \ni x}} \varphi(f,Q),
\]
where the supremum is over all dyadic cubes $Q \subseteq \Omega$ with $x \in Q$ and $\varphi$ satisfies the following properties:
\begin{enumerate}
\item
$\varphi(f,Q) \geq 0$ (nonnegativity),
\item
$\varphi(f+g, Q) \leq \varphi(f,Q) + \varphi(g,Q)$ (subadditivity),
\item
$\varphi(\fint_Q f, Q) \leq \varphi(f,Q)$,
\item
$\varphi(c, Q') \leq \varphi(c,Q)$ whenever $Q' \subset Q$ and $c$ is a constant.
\end{enumerate}
\end{definition}
Properties (1) and (2) imply that $\Tphid f \ge 0$ and the operator $\Tphid$ is subadditive. Moreover, for each $f$, the fact that the maximal function is uncentered means that for every $\alpha \in \R$, the set $\{x \in \Omega: \Tphid_{\Omega}f(x) > \alpha\}$ is the union (possibly empty) of cubes of nonempty interior, hence is open, making the function $\Tphid_{\Omega}f$ measurable.

One can verify the above properties for $\varphi(f,Q) := \fint_Q |f|$, giving $\Tphid = M^d$, for $\varphi(f,Q) := \fint_Q |f-f_Q|$, giving $\Tphid = f^{d,\sharp}$, and for $\varphi(f,Q) := \ell(Q)^{\alpha} \fint_Q |f|$, giving $\Tphid = M^{d,\alpha}$. The fractional maximal function, with $0 \leq \alpha < n$, is defined, for $f \in L_{loc}^1(\Omega)$, by
\begin{equation*}
M^{\alpha} f(x) := \sup_{Q \subseteq \Omega, Q \ni x} \ell(Q)^\alpha \fint_{Q} |f|,
\end{equation*}
where the supremum is taken over all cubes $Q \subseteq \Omega$ with $x \in Q$, and the dyadic analogue, $M^{d,\alpha}f$, is when the supremum is only taken over all dyadic cubes.

Next we prove the boundedness of the dyadic $\varphi$-maximal function from $JN_p^d$ to $LJN_q^d$.

\begin{theorem}
\label{generaldyadicthm}
Let $\Tphid$ be a dyadic $\varphi$-maximal operator. Suppose that for some $q \geq p$, $\Tphid_Q$ is bounded from weak-$L^p(Q)$ to weak-$L^q(Q)$ for any dyadic cube $Q \subseteq \Omega$, in the sense that there exists a constant $C = C(n,p,q,\varphi)$ independent of $Q$ and $f$ such that
\begin{equation}
\label{eq:weaktype}
\left\| \Tphid_Q f \right\|_{L^{q,\infty}(Q)}
\leq C \| f \|_{L^{p,\infty}(Q)},
\quad f \in L^{p,\infty}(Q).
\end{equation}
Then, $\Tphid_\Omega$ is bounded from $JN_p^d(\Omega)$ to  $LJN_q^d(\Omega)$.
\end{theorem}

The theorem will follow from the following lemma.

\begin{lemma}
\label{lem:dyadicmax}
Under the hypotheses of Theorem \ref{generaldyadicthm}, if $f \in JN_p^d(\Omega)$ then for any dyadic cube $Q \subseteq \Omega$ we have
$$\fint_{Q} [\Tphid_\Omega f(x) - \essinf_{Q} \Tphid_\Omega f]\,dx \lesssim  
|Q|^{-\frac{1}{q}} \| f \|_{JN_p^d(Q)},
$$
where the constant in the inequality depends on the constant $C(n,p,q,\varphi)$ in \eqref{eq:weaktype} and also $n$, $p$ and $q$, but is independent of $Q$ and $f$.
\end{lemma}

\begin{proof}[Proof of Theorem \ref{generaldyadicthm}]
Let $\{Q_i\}_{i\in\mathbb N}$ be a collection of pairwise disjoint dyadic subcubes of $\Omega$ and let $f \in JN_p^d(\Omega)$.  Applying Lemma \ref{lem:dyadicmax} to $f$ on each $Q_i$ and recalling that $q\ge p$, we get that
\begin{align*}
\sum_{i=1}^\infty |Q_i| \left( \fint_{Q_i} [\Tphid_\Omega f(x) - \essinf_{Q_i} \Tphid_\Omega f]\,dx \right)^q 
&\lesssim \sum_{i=1}^\infty \| f \|_{JN_p^d(Q_i)}^q
\\
& \le \left( \sum_{i=1}^\infty \| f \|_{JN_p^d(Q_i)}^p \right)^{q/p}
\\
&\le \| f \|_{JN_p^d(\Omega)}^q.
\end{align*}
The last inequality uses the disjoint superadditivity property of $\| \cdot \|^p_{JN_p^d}$, which can be seen by taking, for each $i$, a collection of pairwise disjoint dyadic subcubes of $Q_i$ which almost achieves the supremum in 
$\| f \|_{JN_p^d(Q_i)}^p$, and observing that the union of these collections over $i$ is itself a collection of pairwise disjoint dyadic subcubes of $\Omega$.  We note that this property also applies to the $p$-th power of the non-dyadic $JN_p$ norm.

Taking the supremum over all such collections of $\{Q_i\}_{i\in\mathbb N}$, we get
\begin{equation*}
\left\| \Tphid_\Omega f \right\|_{LJN^d_{q}(\Omega)}
\lesssim \| f \|_{JN_p^d(\Omega)}.
\qedhere
\end{equation*}
\end{proof}

\begin{proof}[Proof of Lemma \ref{lem:dyadicmax}]
Let $f \in JN_p^d(\Omega)$ and fix a dyadic cube $Q \subseteq \Omega$.  To simplify notation, following \cite{bennettdevoresharpley}, we denote $\Tphid_\Omega f$ by $F$ and $\Tphid_Q f$ by $F_1$.  We then have that
$$F = \max(F_1, F_2),$$
where $F_1$ represents the {\em local} part of the maximal function relative to $Q$, while $F_2$, the {\em global} part, is given by $F_2(x) = \sup {\mathcal F}_x$ where
$${\mathcal F}_x = \{\varphi(f,Q'): Q' \text{ dyadic },\, x\in Q' \subseteq \Omega,\, |Q' \cap \Omega\setminus Q| > 0\} .
$$
We can then write $Q = E_1 \cup E_2$, where 
$$E_1 = \{x \in Q: F_1(x) \ge F_2(x)\}$$ 
and 
$$E_2 = \{x \in Q: F_2(x) > F_1(x)\},$$
so $F = F_1$ on $E_1$ and $F = F_2$ on $E_2$.

We claim that $F_2$ is constant on $Q$.  This is a consequence of the dyadic nature of the maximal function and the properties of $\varphi$.  In fact, if $Q' \subset \Omega$ is a dyadic cube with $|Q' \cap \Omega\setminus Q| > 0$ then we must have that $Q' \supset Q$ and therefore $\varphi(f, Q') \in {\mathcal F}_x$ for all $x \in Q$, so ${\mathcal F}_x$ is independent of the choice of $x \in Q$, meaning $F_2$ is constant on $Q$.

As a consequence, we have that $F$ is constant on $E_2$ and when computing the oscillation of $F$ we can restrict ourselves to $E_1$, where $F = F_1$, namely
\begin{equation}
\int_{Q} [F(x) - \essinf_{Q} F]\,dx
= \int_{E_1} [F(x) - \essinf_{Q} F]\,dx
= \int_{E_1} [F_1(x) - \essinf_{Q} F] \,dx.
\label{eq:E1F1}
\end{equation}
For any $x \in Q$, applying conditions (4) and (3) on $\varphi$ in Definition \ref{generaldyadicdef} with $c = f_{Q} = \fint_{Q} f$, we get that  
\begin{equation}
\label{eq:QiOmega}
\Tphid_{Q} (f_{Q})(x)
= \sup_{Q' \subseteq Q, Q'\ni x} \varphi(f_{Q}, Q')
= \varphi(f_{Q}, {Q} )
\leq \varphi (f, {Q})
\leq \essinf_{Q} \Tphid_\Omega f.
\end{equation}
Therefore,
\begin{equation*}
\Tphid_{Q}f(x) - \essinf_{Q} \Tphid_\Omega f
\leq \Tphid_{Q}f(x) - \Tphid_{Q}(f_{Q})(x)
\leq \Tphid_{Q}(f-f_{Q})(x),
\end{equation*}
where we used the subadditivity of $\Tphid_Q$.  Noting that the left-hand side is just $F_1(x) - \essinf_Q F$, we get that
\begin{equation}
\int_{E_1} [F_1(x) - \essinf_{Q} F] \,dx
\leq \int_{E_1} \Tphid_{Q} (f - f_{Q})(x) \,dx
\leq \int_{Q} \Tphid_{Q} (f - f_{Q})(x) \,dx.
\label{eq:F1-Tphid}
\end{equation}

Now, using the weak-type boundedness hypothesis \eqref{eq:weaktype} on $\Tphid_{Q}$ and the John-Nirenberg lemma for $JN_p^d(Q)$ (see \cite[Lemma 3]{johnnirenberg}, which can be proved using only dyadic cubes and with constants independent of $Q$, see also \cite{berkovitskinnunenmartell}), we get
\begin{equation*}
\left\|\Tphid_{Q}(f - f_{Q}) \right\|_{L^{q,\infty}(Q)}^q
 \lesssim \| f - f_{Q} \|_{L^{p,\infty}(Q)}^q
\lesssim \| f \|_{JN_p^d(Q)}^q.
\end{equation*}
Setting $\alpha = |Q|^{-\frac{1}{q}} \| f \|_{JN_p^d(Q)}$ and writing the integral \eqref{eq:F1-Tphid} using the distribution function, we have
\begin{align*}
\int_{Q} \Tphid_{Q}(f-f_{Q})(x)\, dx
&= \int_0^\infty |\{ x \in Q: \Tphid_{Q}(f-f_{Q})(x) > \lambda \}|\, d \lambda
\\
&\lesssim \| f \|_{JN_p^d(Q)}^q \int_{\alpha} ^\infty \lambda^{-q} \, d \lambda + \int_0^{\alpha} |Q|\, d \lambda
\\
&= \frac{1}{q-1} \| f \|_{JN_p^d(Q)}^q \alpha^{1-q}  + |Q|\alpha
= \frac{q}{q-1}  |Q|^{1-\frac{1}{q}} \| f \|_{JN_p^d(Q)}.
\end{align*}
Dividing both sides by $|Q|$ and using \eqref{eq:E1F1} and \eqref{eq:F1-Tphid} gives the result of the lemma.
\end{proof}
Note that in the proof of Lemma \ref{lem:dyadicmax} above we only used the hypothesis \eqref{eq:weaktype} for the particular cube $Q$ on which we are proving the estimate.

Because the dyadic Hardy-Littlewood, fractional and sharp maximal operators all have the weak $L^p-L^q$ boundedness as required in Theorem \ref{generaldyadicthm}
{(see, for instance, \cite[Theorem 3.5]{kawasuminakaishi})}, all three of them are bounded from $JN_p^d$ to $LJN_q^d$. Note that for the dyadic Hardy-Littlewood and sharp maximal operators we have $q = p$.
For the dyadic fractional maximal operator we have the weak $L^p-L^q$ boundedness assuming that $0 \leq \alpha < n/p$, and in that case $q = \frac{np}{n - \alpha p} \geq p$.

{By using lower oscillations, we are able to show the following result, which is a stronger version of \cite[Theorem 4.3]{kinnunenmyyryläinen}.}

\begin{theorem}
\label{dyadicmaximalfunctiontheorem}
Let $\Tphid$ be a dyadic $\varphi$-maximal operator. Suppose that for any dyadic cube $Q \subseteq \Omega$, $\Tphid_Q$ satisfies the weak-type estimate
\begin{equation}
\label{weaktypeestimate}
\left\| \Tphid_Q f \right\|_{L^{1,\infty}(Q)}
\leq C \| f \|_{L^1(Q)}, \quad f \in L^1(Q),
\end{equation}
with $C = C(n,\varphi)$ independent of $Q$ and $f$.
Then $f \mapsto (\Tphid_\Omega f)^{1/p}$ is bounded from $L^1(\Omega)/\R$ to  $LJN_p^d(\Omega)$, i.e.
\begin{equation}
\label{dyadicmaximalfunctionresult}
\left\| \left( \Tphid_\Omega f \right)^{\frac{1}{p}} \right\|_{LJN_p^d(\Omega)}^p
\lesssim \inf_{c \in \R} \|f-c\|_{L^1(\Omega)}, \quad f \in L^1(\Omega)/\R,
\end{equation}
where the constant in the inequality depends only on $p$ and the constant $C$ in \eqref{weaktypeestimate}.
\end{theorem}

\begin{proof}
Let $\{Q_i\}_{i\in\mathbb N}$ be a collection of pairwise disjoint dyadic subcubes of $\Omega$ and let $f \in L^1(\Omega)/\R$.
Denote
\[
E_i = \{ x \in Q_i : \Tphid_\Omega f(x) = \Tphid_{Q_i}f(x) \},\quad i\in\mathbb N .
\]
As in the proof of Lemma \ref{lem:dyadicmax}, for every $i\in\mathbb N$ we obtain, analogously to \eqref{eq:E1F1},
$$(\Tphid_\Omega f(x))^{1/p} - \essinf_{Q_i} (\Tphid_\Omega f)^{1/p} = 0, \quad x \in Q_i \setminus E_i.$$
We also have, as in \eqref{eq:QiOmega}, $\Tphid_{Q_i} (f_{Q_i})(x) \leq \essinf_{Q_i} \Tphid_\Omega f$ for all $x \in Q_i$.
Therefore, when $x \in E_i$, we can write, using the fact that $1/p < 1$,
\begin{align*}
\left( \Tphid_\Omega f(x) \right)^{1/p} - \essinf_{Q_i} \left( \Tphid_\Omega f \right)^{1/p}
&\leq \left( \Tphid_\Omega f(x) - \essinf_{Q_i} \Tphid_\Omega f \right)^{1/p}
\\
&\leq \left( \Tphid_{Q_i}f(x) - \Tphid_{Q_i}(f_{Q_i})(x) \right)^{1/p}
\\
&\leq \left( \Tphid_{Q_i}(f-f_{Q_i})(x) \right)^{1/p},
\end{align*}
where we used the subadditivity of $\Tphid_{Q_i}$.
This implies that
\begin{align*}
&\int_{Q_i} \left[ \left( \Tphid_\Omega f(x) \right)^{1/p} - \essinf_{Q_i} \left( \Tphid_\Omega f \right)^{1/p}\right] dx
\\
= &\int_{E_i} \left[ \left( \Tphid_\Omega f(x) \right)^{1/p} - \essinf_{Q_i} \left( \Tphid_\Omega f \right)^{1/p} \right] dx
\leq \int_{E_i} \left( \Tphid_{Q_i} (f - f_{Q_i})(x) \right)^{1/p} dx
\\
\leq &\int_{Q_i} \left( \Tphid_{Q_i} (f - f_{Q_i})(x) \right)^{1/p} dx.
\end{align*}
From Cavalieri's principle and the weak-type estimate, we obtain
\begin{align*}
\int_{Q_i} &\left( \Tphid_{Q_i}(f-f_{Q_i})(x) \right)^{1/p} dx
= \frac{1}{p} \int_0^\infty \lambda^{\frac{1}{p}-1} |\{ x \in Q_i: \Tphid_{Q_i}(f-f_{Q_i})(x) > \lambda \}| \,d \lambda
\\
&\leq \frac{1}{p} \int_0^{\|f-f_{Q_i}\|_{L^1(Q_i)}|Q_i|^{-1}} \lambda^{\frac{1}{p}-1} |Q_i|\, d \lambda
\\
&+ \frac{C(n,\varphi)}{p} \int_{\|f-f_{Q_i}\|_{L^1(Q_i)}|Q_i|^{-1}}^\infty \lambda^{\frac{1}{p}-2}  \|f-f_{Q_i}\|_{L^1(Q_i)}\, d \lambda
\\
&= C(n,p,\varphi) |Q_i|^{1-\frac{1}{p}} \|f-f_{Q_i}\|_{L^1(Q_i)}^{1/p}.
\end{align*}
Therefore, we can conclude that for any $c \in \R$,
\begin{align*}
&\sum_{i=1}^\infty |Q_i| \left( \fint_{Q_i} \left( \Tphid_\Omega f(x) \right)^{1/p} - \essinf_{Q_i} \left( \Tphid_\Omega f \right)^{1/p} dx \right)^p
\\
& \leq  C(n,p,\varphi)^p\sum_{i=1}^\infty |Q_i|^{1-p} \left( |Q_i|^{1-\frac{1}{p}} \|f-f_{Q_i}\|_{L^1(Q_i)}^{1/p} \right)^p
\\
 &\lesssim \sum_{i=1}^\infty \|f-f_{Q_i}\|_{L^1(Q_i)}
\le \sum_{i=1}^\infty 2 \|f-c\|_{L^1(Q_i)}
\leq 2 \|f-c\|_{L^1(\Omega)}.
\end{align*}
Taking the supremum over all collections of $\{Q_i\}_{i\in\mathbb N}$, we get
\begin{equation*}
\left\| \left( \Tphid_\Omega f \right)^{1/p} \right\|_{LJN_p^d(\Omega)}^p
\lesssim \| f-c \|_{L^1(\Omega)}.
\end{equation*}
Taking the infimum over all $c \in \R$, we get the desired inequality.
\end{proof}

Because the dyadic Hardy-Littlewood and sharp maximal operators satisfy the weak type estimate \eqref{weaktypeestimate} as is required in Theorem \ref{dyadicmaximalfunctiontheorem}, both of them satisfy \eqref{dyadicmaximalfunctionresult}.

\end{document}